\documentclass[11pt]{amsart}

\usepackage{amssymb,enumitem,needspace}
\usepackage[mathscr]{eucal}
\usepackage{microtype}
\usepackage[pdftex,pagebackref,bookmarksnumbered,bookmarksopen,colorlinks,citecolor=blue,linkcolor=blue]{hyperref}

\newtheorem{theorem}{Theorem}[section]
\newtheorem{lemma}[theorem]{Lemma}
\newtheorem{corollary}[theorem]{Corollary}
\theoremstyle{definition}
\newtheorem{proposition}[theorem]{Proposition}

\theoremstyle{remark}

\numberwithin{equation}{section}

\newlist{theoremitems}{enumerate}{1}
\setlist[theoremitems]{label=\textup{(\roman*)},ref=(\roman*),leftmargin=2.3em,topsep=.3em,itemsep=.4em,parsep=0pt}

\newcommand{\R}{\mathbb{R}}
\newcommand{\Z}{\mathbb{Z}}
\newcommand{\N}{\mathbb{N}}
\newcommand{\E}{\mathbb{E}}
\newcommand{\Prob}{\mathbb{P}}
\newcommand{\Dcal}{\mathcal{D}}
\newcommand{\Scal}{\mathcal{S}}
\newcommand{\ind}{\mathbf{1}}
\DeclareMathOperator{\supp}{supp}
\DeclareMathOperator{\Var}{Var}
\DeclareMathOperator{\intr}{int}
\hypersetup{pdftitle={Failure of weak type (1,1) for the lacunary spherical maximal operator},
  pdfsubject={Research draft in harmonic analysis}}

\begin{document}

\author{Xudong Lai and Siyu Liu}

\address{Xudong Lai:
Institute for Advanced Study in Mathematics\\
Harbin Institute of Technology\\
Harbin
150001\\
China;
Zhengzhou Advanced Research Institute\\
Harbin Institute of Technology\\
Zhengzhou
450000\\
China}
\email{xudonglai@hit.edu.cn\ xudonglai@mail.bnu.edu.cn}

\address{Siyu Liu:
Institute for Advanced Study in Mathematics\\
Harbin Institute of Technology\\
Harbin
150001\\
China}
\email{syliu@stu.hit.edu.cn\ siyulliu@icloud.com}

\title[Lacunary spherical means at the $L^1$ endpoint]{Failure of weak type $(1,1)$ for the lacunary spherical maximal operator}



\begin{abstract}
We prove that the lacunary spherical maximal operator on~$\R^d$ fails to be of weak type~$(1,1)$ in every dimension~$d\ge2$. For~$M$ consecutive powers of two the weak type constant is at least~$c_d\log(2+M)$, even for characteristic functions of finite unions of cubes. If the smallest radius is at least~$8$, there is a smooth probability density whose spherical average at each radius exceeds a fixed height~$\lambda_d>0$ on a set of measure at least~$c_d\log(2+M)/M$. These sets are pairwise disjoint. The construction uses the same directions at several radii and relies on estimates for line projections of random densities. We also construct a compactly supported integrable function whose dyadic spherical means have infinite upper limit almost everywhere on the unit cube as the radii tend to zero. For the same function, every large-radius tail of the maximal operator has level sets of infinite measure at every positive height.
\end{abstract}
\maketitle
\section{Introduction}\label{sec:intro}

Let~$d\ge2$ be an integer and let~$\sigma$ be normalized surface measure on the unit sphere~$S^{d-1}\subset\R^d$. For~$f\in L^1(\R^d)$ and~$r>0$ we write
\begin{equation}\label{eq:operators}
 A_r f(x)=\int_{S^{d-1}}f(x-r\omega)\,d\sigma(\omega)\,,\qquad
 M_{\rm lac}f(x)=\sup_{k\in\Z}|A_{2^k}f(x)|\,.
\end{equation}
Each~$A_r$ maps~$L^1(\R^d)$ to itself with norm one. By Fubini's theorem the dyadic averages are defined on a common set of full measure, and~$M_{\rm lac}f$ is a measurable function with values in~$[0,\infty]$, defined up to a null set.

We show that~$M_{\rm lac}$ fails to be of weak type~$(1,1)$. In fact, the weak type constant for the maximum over~$M$ consecutive powers of two grows at least logarithmically in~$M$. When the smallest radius is at least~$8$, we can fix a height depending only on~$d$ and obtain a lower bound at that height for each of the~$M$ averages separately.

Write~$B=B(0,1)\subset\R^d$ for the open unit ball and~$|E|$ for Lebesgue measure in the ambient Euclidean space.

\begin{theorem}\label{thm:main}
For each integer~$d\ge2$ there exist constants~$\lambda_d,c_d>0$ with the following property. For every pair of integers~$M\ge1$ and~$h\ge3$ there exists a nonnegative~$f\in C_c^\infty(B)$ of integral one such that
\begin{equation}\label{eq:each}
 \lambda_d|\{x:A_{2^k}f(x)>\lambda_d\}|
 \ge c_d\,\frac{\log(2+M)}{M}\qquad(h\le k<h+M,\ k\in\Z)\,.
\end{equation}
The same~$f$ satisfies
\begin{equation}\label{eq:main}
 \lambda_d\left|\left\{x:\max_{h\le k<h+M} A_{2^k}f(x)>\lambda_d\right\}\right|
 \ge c_d \log(2+M)\,.
\end{equation}
\end{theorem}

The passage from~\eqref{eq:each} to~\eqref{eq:main} uses only the support of~$f$. Indeed, by~\eqref{eq:operators},
\begin{equation*}
 \supp A_{2^k}f\subseteq\{x\in\R^d:\big||x|-2^k\big|\le1\}\,.
\end{equation*}
These shells are pairwise disjoint for~$k\ge3$, so~\eqref{eq:main} follows by adding~\eqref{eq:each} over~$k$. Since~$\|f\|_1=1$, the left side of~\eqref{eq:main} is a lower bound for the weak type constant. In Corollary~\ref{cor:indicators} we obtain the same logarithmic lower bound for characteristic functions of finite unions of cubes, with a height that may depend on the set.

We can also exhibit the failure of the endpoint estimate at both ends of the sequence of radii with a single integrable function.

\begin{theorem}\label{thm:divergence}
For every integer~$d\ge2$ there exists a nonnegative, compactly supported~$g\in L^1(\R^d)$ such that
\begin{equation}\label{eq:divergence}
 \limsup_{k\to-\infty} A_{2^k}g(x)=+\infty
 \quad\text{for almost every }x\in[0,1]^d\,,
\end{equation}
and for every~$\lambda>0$ and every~$h\in\Z$,
\begin{equation}\label{eq:far-tail}
       |\{x:\sup_{k\ge h} A_{2^k}g(x)>\lambda\}|=+\infty\,.
\end{equation}
\end{theorem}

For a compactly supported representative of~$g$ and each fixed~$x$, $A_{2^k}g(x)=0$ for all sufficiently large~$k$. The infinite measure in~\eqref{eq:far-tail} comes from level sets that move out to infinity.

\subsection{Finite sets of radii}

The logarithm in Theorem~\ref{thm:main} comes from treating several radii at once. In fact the construction applies to arbitrary finite sets of radii. For a nonempty finite set~$\Scal\subset(0,\infty)$ and an integer~$L\ge1$, partition~$(0,\infty)$ into intervals~$[2^{jL},2^{(j+1)L})$, $j\in\Z$. The number of intervals meeting~$\Scal$ is
\begin{equation}\label{eq:interval-count}
 K_L(\Scal)=\#\{j\in\Z:\Scal\cap[2^{jL},2^{(j+1)L})\ne\varnothing\}\,.
\end{equation}

\begin{theorem}\label{thm:general}
For each integer~$d\ge2$ there are constants~$\lambda_d,\kappa_d>0$ such that for every nonempty finite set~$\Scal\subset[8,\infty)$ and every integer~$L\ge1$ there is a nonnegative~$f\in C_c^\infty(B)$ of integral one with
\begin{equation}\label{eq:general}
 \lambda_d|\{x:A_s f(x)>\lambda_d\}|
     \ge \frac{\kappa_d}{\max\{K_L(\Scal),2^{(d-1)L}\}}
                         \qquad(s\in\Scal)\,.
\end{equation}
\end{theorem}

Taking~$L$ larger allows more radii in one interval, at the expense of the factor~$2^{(d-1)L}$. For consecutive powers of two we can take~$L$ comparable to~$\log(2+M)$ and still keep both quantities in the denominator of~\eqref{eq:general} of order at most~$M/L$. We use~$\lesssim_d$ and~$\gtrsim_d$ for inequalities up to a positive factor depending only on~$d$.

\begin{proof}[Proof of Theorem~\ref{thm:main} assuming Theorem~\ref{thm:general}]
Let~$\Scal=\{2^k:k\in\Z,\ h\le k<h+M\}$. Since~$h\ge3$ we have~$\Scal\subset[8,\infty)$. Choose
\begin{equation}\label{eq:length-choice}
 L=1+\left\lfloor\frac{\log_2 M}{2(d-1)}\right\rfloor\,.
\end{equation}
Apart from at most two intervals at the ends, each occupied interval in~\eqref{eq:interval-count} contains~$L$ consecutive radii. Also~$L\le2^{L-1}\le\sqrt M$. Thus
\begin{equation*}
 K_L(\Scal)\le2+\frac ML\le\frac{3M}{L}\,,\qquad
 2^{(d-1)L}\le 2^{d-1}\sqrt M\le2^{d-1}\frac ML\,.
\end{equation*}
By~\eqref{eq:general} there is one~$f$ for which
\begin{equation*}
 \lambda_d|\{x:A_s f(x)>\lambda_d\}|
 \gtrsim_d \frac LM\gtrsim_d\frac{\log(2+M)}{M}\qquad(s\in\Scal)\,.
\end{equation*}
This proves~\eqref{eq:each}, and summing over the disjoint shells gives~\eqref{eq:main}.
\end{proof}

If we allow the height to vary, we can remove the restriction~$\min\Scal\ge8$ by dilation. For every nonempty finite set~$\Scal\subset(0,\infty)$ define
\begin{equation}\label{eq:weak-constant}
 \mathfrak W(\Scal)=
 \sup_{\substack{0\le f\in C_c^\infty(B)\\ \int f=1}}
       \left\|\max_{s\in\Scal} A_s f\right\|_{1,\infty}\,,
 \qquad \|u\|_{1,\infty}=\sup_{\lambda>0}\lambda|\{x:|u(x)|>\lambda\}|\,.
\end{equation}
Here~$\|\cdot\|_{1,\infty}$ denotes the weak~$L^1$ quasi-norm of a measurable function on~$\R^d$. Since the supremum defining~$\mathfrak W(\Scal)$ is restricted to smooth probability densities in~$B$, any lower bound for it applies to the weak type constant on all of~$L^1(\R^d)$.

\begin{corollary}\label{cor:interval}
Fix an integer~$d\ge2$ and a nonempty finite set of radii~$\Scal\subset(0,\infty)$. Put~$H=1+\log_2(\max\Scal/\min\Scal)$. Then
\begin{equation}\label{eq:norm-growth}
 \mathfrak W(\Scal)
 \ge \kappa_d\sup_{L\in\N,\ L\ge1}
       \frac{\#\Scal}{\max\{K_L(\Scal),2^{(d-1)L}\}}
 \gtrsim_d \#\Scal\,\frac{\log(2+H)}{H}\,.
\end{equation}
In particular, for any~$B_0>1$, if~$M=\#\Scal$ and~$\max\Scal/\min\Scal\le B_0^M$, then~$\mathfrak W(\Scal)\gtrsim_{d,B_0}\log(2+M)$.
\end{corollary}

\begin{proof}
We first separate the shells belonging to distinct elements of~$\Scal$ without changing~$K_L(\Scal)$. For a fixed integer~$L\ge1$ take~$t=2^{mL}$ with~$m\ge0$ an integer so large that~$t\min\Scal\ge8$ and~$t|s-s'|>2$ whenever~$s,s'\in\Scal$ are distinct. Multiplication by~$t$ shifts the index~$j$ in~\eqref{eq:interval-count} by~$m$, so~$K_L(t\Scal)=K_L(\Scal)$.

Apply Theorem~\ref{thm:general} to~$t\Scal$. For the resulting~$f$ let~$u(x)=t^d f(tx)$, $x\in\R^d$. Then~$\int u=1$, $\supp u\subset B$ since~$t\ge1$, and
\begin{equation}\label{eq:rescaling}
 A_su(x)=t^d A_{ts}f(tx)\,.
\end{equation}
We take the level~$t^d\lambda_d$ in~\eqref{eq:weak-constant}. By~\eqref{eq:rescaling} and disjointness of the shells of radii~$ts$, $s\in\Scal$,
\begin{align*}
 \mathfrak W(\Scal)
 &\ge t^d\lambda_d|\{x:\max_{s\in\Scal}A_su(x)>t^d\lambda_d\}|\\
 &=\lambda_d\sum_{s\in\Scal}|\{y:A_{ts}f(y)>\lambda_d\}|\\
 &\ge \frac{\kappa_d\,\#\Scal}{\max\{K_L(\Scal),2^{(d-1)L}\}}\,.
\end{align*}
Taking the supremum over~$L$ proves the first inequality in~\eqref{eq:norm-growth}.

The numbers~$\log_2 s$, $s\in\Scal$, lie in an interval of length~$H-1$. Thus~$K_L(\Scal)\le2+H/L$. With~$H$ in place of~$M$ in~\eqref{eq:length-choice}, we again have~$2^{(d-1)L}\le2^{d-1}H/L$ and~$L\gtrsim_d\log(2+H)$. Substitution proves the second inequality in~\eqref{eq:norm-growth}. Finally, if~$\#\Scal=M$ and~$\max\Scal/\min\Scal\le B_0^M$, then~$H\le(1+\log_2 B_0)M$. The last assertion follows since~$x\mapsto\log(2+x)/x$ decreases on~$[1,\infty)$.
\end{proof}

\subsection{The endpoint problem}

The question, recorded for instance by Roos and Seeger~\cite[Problem~2.1]{RS}, is whether there is a finite constant~$C_d$ such that
\begin{equation}\label{eq:question}
 \lambda|\{x:M_{\rm lac}f(x)>\lambda\}|\le C_d\|f\|_1
 \qquad(f\in L^1(\R^d),\ \lambda>0)\,.
\end{equation}
Theorem~\ref{thm:main} gives a negative answer. For~$1<p\le\infty$ the~$L^p$ boundedness of~$M_{\rm lac}$ goes back to Calder\'on and to Coifman and Weiss. Christ~\cite{Christ} proved boundedness from the real Hardy space~$H^1(\R^d)$ to~$L^{1,\infty}(\R^d)$. For radial functions in~$L^1$,~\eqref{eq:question} follows from Seeger, Wainger and Wright~\cite[Theorem~1.1]{SWW}, since~$2^\Z\cap[2^k,2^{k+1})=\{2^k\}$ for each~$k\in\Z$. We refer to~\cite[Section~2]{RS} for further background.

For general functions, estimates close to~\eqref{eq:question} have been obtained by allowing a logarithmic factor in the integral on the right. Write~$\mathcal L_j$ for the~$j$-fold iterate of~$t\mapsto\log(100+t)$ on~$[0,\infty)$. In the notation
\begin{equation*}
 \lambda|\{x:M_{\rm lac}f(x)>\lambda\}|
 \le C\int_{\R^d}|f(x)|\,\Phi\left(\frac{|f(x)|}{\lambda}\right)\,dx\,,
\end{equation*}
Seeger, Tao and Wright~\cite[Theorem, (1.3)]{STW} proved the estimate with~$\Phi=\mathcal L_2$. Cladek and Krause~\cite[Propositions~1.1 and~1.2]{CK} obtained it with~$\Phi=\mathcal L_3$ for characteristic functions and, for each~$\varepsilon>0$, with~$\Phi=\mathcal L_3\mathcal L_4^{1+\varepsilon}$ for arbitrary functions. For the latter choice of~$\Phi$, comparison with~\eqref{eq:main} at~$\lambda=\lambda_d$ shows how concentrated the examples in Theorem~\ref{thm:main} must be. Since~$\int f=1$ and~$\Phi$ is increasing,
\begin{equation*}
 \log(2+M)\lesssim_{d,\varepsilon}
 \int_{\R^d} f(x)\,\Phi\left(\frac{f(x)}{\lambda_d}\right)\,dx
 \le\Phi\left(\frac{\|f\|_\infty}{\lambda_d}\right)\,.
\end{equation*}

For general averaging measures, polynomial Fourier decay alone does not imply even the~$H^1$ estimate. Zhou~\cite[Theorem~1.1]{Zhou} constructed a compactly supported, absolutely continuous probability measure with such decay for which the dyadic maximal operator fails to map~$H^1$ to~$L^{1,\infty}$. For spherical means, Christ's theorem and Theorem~\ref{thm:main} show that the weak estimate holds on~$H^1$ and fails on~$L^1$.

\subsection{Outline of the proof}

For a single large radius~$s$ one can obtain a large level set by concentrating mass in a small ball. To see the limitation of this example, put~$n=d-1$ and consider the probability density~$f_\delta=\ind_{\delta B}/|\delta B|$ for~$0<\delta\le1$. For~$s\ge8$ we have
\begin{equation*}
 |\supp A_sf_\delta|\lesssim_d s^n\delta\,,\qquad
 \|A_sf_\delta\|_\infty\lesssim_d\frac{1}{s^n\delta}\,.
\end{equation*}
Indeed, the support lies in the shell~$\big||x|-s\big|\le\delta$, and the directions~$\omega$ with~$x-s\omega\in\delta B$ lie in a cap of measure at most~$C_d(\delta/s)^n$. For~$\delta=s^{-n}$, the average has integral one, bounded support volume and bounded supremum. It must exceed a fixed positive constant on a set of measure bounded below. For fixed~$\delta$ and~$\lambda>0$, only radii~$s\ge8$ with~$s^n\delta\lesssim_d1/\lambda$ can contribute above height~$\lambda$. For dyadic~$s$ the sum of the shell volumes over these radii is~$O_d(1/\lambda)$.

\paragraph{Reusing a set of directions.}
Let~$f\in C_c^\infty(B)$ be nonnegative with~$\int f=1$. We restrict the integral defining~$A_sf$ to a compact set~$P\subset S^{d-1}$ of measure~$m=\sigma(P)$. Write~$A_s^Pf$ for this restricted integral. It has mass~$m$. As we show in Lemma~\ref{lem:criterion}, to obtain a level set of measure at least~$c_dm$ at a fixed positive height, it suffices to have
\begin{equation*}
 |\supp f+sP|\lesssim_d m\,,\qquad
 \|A_s^P f\|_2^2\lesssim_d m\,.
\end{equation*}
If we assigned disjoint sets of directions to individual radii, their measures would sum to at most one. We use one set~$P$ for all~$s\in\Scal\cap[R,2^LR)$ in each occupied interval. For consecutive powers of two, the same portion of the sphere can then contribute at~$L$ different radii.

Let~$\beta=\min\{K_L(\Scal)^{-1},2^{-nL}\}$. We seek sets~$P$ of measure comparable to~$\beta$. For~$s\in\Scal\cap[R,2^LR)$ put~$\rho=R/s$ and~$\Gamma=R^n/\beta$. We first construct a density~$g$ for which, on a set~$V$ of directions of measure bounded below,
\begin{equation*}
 |\supp g+sV|\lesssim_d\frac{s^n}{\Gamma}\,,\qquad
 \|A_s^V g\|_2^2\lesssim_d\frac{\Gamma}{s^n}\,.
\end{equation*}
We then multiply~$g$ by a weight, normalize its integral and restrict the directions to~$P\subseteq V$. The respective bounds acquire factors~$\rho^n$ and~$\rho^{-n}\beta^2$, up to dimensional constants and arbitrarily small errors. The dependence on~$s$ cancels, since
\begin{equation*}
 \rho^n\frac{s^n}{\Gamma}=\beta\,,\qquad
 \rho^{-n}\beta^2\frac{\Gamma}{s^n}=\beta\,.
\end{equation*}
To obtain these factors we use the identity~$\rho x'=\rho y'+R\omega'$ for~$x=y+s\omega$, where primes denote the first~$n$ coordinates. On a fine lattice the restriction on~$R\omega'$ is common to all the radii. The weight imposes simultaneous restrictions on~$\rho y'$ for the finitely many ratios~$\rho$.

\paragraph{The role of projections.}
How can we concentrate~$g$ without spoiling the estimates for radii treated earlier? We keep the supports nested, which preserves the volume bounds. The difficulty is to keep the square integrals from increasing too much. We replace the current density by a sum of small copies of random densities. Near each copy, integration over a sphere is approximated by integration over a hyperplane. The thickness of the region swept out by the copy is thus related to the length of its projection onto the normal line. The square integral of the spherical average is related to the square integral of the projected density.

The problem of prescribing projections of sets goes back to Davies and Falconer~\cite{Falconer}. Chang, McDonald and Taylor~\cite[Theorem~1.3]{CMT} studied a nonlinear version in the plane. For estimates of average projection lengths of random Cantor sets see Chang, Shmerkin and Suomala~\cite{CSS}. Here we need short projections in the directions still available and small square integrals of the projected densities in the directions already chosen. Within each copy we distribute mass near random line segments. For the segment from~$-V$ to~$V$ and a unit vector~$\theta$, the projected length is~$2|\theta\cdot V|$. The probability that this length is small is determined to first order by the integral of the density of~$V$ over~$\theta^\perp$. We show by induction on dimension that these section values can approximate any bounded nonnegative measurable function in measure on a coordinate patch.

\paragraph{Organization.}
In Section~\ref{sec:selection} we select directions common to several radii and state Proposition~\ref{prop:replace}. Section~\ref{sec:tree} develops the projection estimates needed for its proof. We pass from projections to spherical averages in Section~\ref{sec:replacement}, where we prove Proposition~\ref{prop:replace}. In Section~\ref{sec:iteration} we iterate the construction to prove Theorem~\ref{thm:general}. Section~\ref{sec:divergence} treats characteristic functions and proves Theorem~\ref{thm:divergence}.

\paragraph{Conventions and notation.}
We write~$\N=\{1,2,\ldots\}$, use~$\log$ for the natural logarithm and~$\log_2$ for the logarithm to base two. Throughout the construction~$n=d-1$ and~$b_d$ denotes the unnormalized area of~$S^{d-1}$. A \emph{probability density in~$B$} will mean a nonnegative~$f\in C_c^\infty(B)$ with~$\int_{\R^d}f=1$, extended by zero to~$\R^d$. Constants denoted by~$C_d$ or~$c_d$ in estimates may change from line to line and depend only on~$d$. We use the same convention with other subscripts.
\section{Selection of directions}\label{sec:selection}

Suppose that~$f$ is a probability density in~$B$ and that we integrate over a set of directions of measure~$m$. The resulting average has integral~$m$ at every radius. If its support has volume at most~$Cm$, a fixed fraction of that integral comes from points where the average exceeds~$1/(2C)$. We shall also need an upper bound for the square integral, since the mass above this level could otherwise be concentrated on a set of very small measure.

\subsection{A criterion for a large level set}

We work in a single coordinate patch of the sphere. Recall that~$n=d-1$, and let
\begin{equation}\label{eq:patch}
 \Theta=\left\{\frac{(x,1)}{\sqrt{1+|x|^2}}:x\in[-1,1]^n\right\}
 \subset S^{d-1}\,,\qquad a=\sigma(\Theta)>0\,.
\end{equation}
We call a compact set~$U\subseteq\Theta$ \emph{admissible} if its boundary in~$S^{d-1}$ has~$\sigma$-measure zero. Both~$\Theta$ and~$\varnothing$ are admissible, as are finite unions and intersections of admissible sets.

For~$s>0$ and an admissible set~$U$ we define~$A_s^U:L^p(\R^d)\to L^p(\R^d)$, $1\le p\le\infty$, by
\begin{equation}\label{eq:restricted-average}
 A_s^U f(x)=\int_U f(x-s\omega)\,d\sigma(\omega)\,.
\end{equation}
We keep the normalization of~$\sigma$ on the whole sphere. Thus~$\|A_s^U f\|_p\le \sigma(U)\|f\|_p$ by Minkowski's inequality. For a probability density~$f$ in~$B$ we shall estimate
\begin{align}
 \mathcal K_s(f,U)&=\supp f+sU
       =\{y+s\omega:y\in\supp f,\ \omega\in U\}\,,\label{eq:image}\\
 E_s(f,U)&=s^n\|A_s^U f\|_2^2\,.\label{eq:energy}
\end{align}
The factor~$s^n$ in~\eqref{eq:energy} accounts for the area~$b_ds^n$ of a sphere of radius~$s$. From~\eqref{eq:restricted-average} and~\eqref{eq:image}, by positivity and Fubini's theorem,
\begin{equation}\label{eq:positive}
 0\le A_s^U f\le A_s f\,,\qquad
 \int_{\R^d} A_s^U f=\sigma(U)\,,\qquad
 \supp A_s^U f\subseteq\mathcal K_s(f,U)\,.
\end{equation}

\begin{lemma}\label{lem:criterion}
Let~$f$ be a probability density in~$B$ and let~$U\subseteq\Theta$ be admissible. Suppose that for some~$s>0$ and~$C\ge1$,
\begin{equation}\label{eq:criterion}
 |\mathcal K_s(f,U)|\le C\,\sigma(U)\,,\qquad
 E_s(f,U)\le C s^n\sigma(U)\,.
\end{equation}
Then, for~$\lambda=1/(2C)$,
\begin{equation*}
 \lambda|\{x:A_s f(x)>\lambda\}|\ge \frac{\sigma(U)}{8C^2}\,.
\end{equation*}
\end{lemma}

\begin{proof}
We may assume~$m=\sigma(U)>0$. Writing~$T=A_s^U f$, we split its integral at height~$\lambda$. By~\eqref{eq:positive}, Cauchy--Schwarz and~\eqref{eq:criterion},
\begin{align*}
 m&=\int_{\{T\le\lambda\}}T+\int_{\{T>\lambda\}}T\\
  &\le\lambda|\mathcal K_s(f,U)|+\|T\|_2\,|\{A_s f>\lambda\}|^{1/2}\\
  &\le \tfrac12 m+(Cm)^{1/2}|\{A_s f>\lambda\}|^{1/2}\,.
\end{align*}
Hence~$|\{A_s f>\lambda\}|\ge m/(4C)$, as required.
\end{proof}

\subsection{Simultaneous restrictions on the spatial variable}

Consider radii~$R\le s\le R/\tau$, where~$R>0$ and~$0<\tau\le1$. For~$x=(x',x_d)\in\R^n\times\R$, the relation~$x=y+s\omega$ gives
\begin{equation*}
 \rho x'=\rho y'+R\omega'\,,\qquad \rho=R/s\,.
\end{equation*}
Only the first summand on the right depends on~$s$ when~$y$ and~$\omega$ are fixed. We can therefore impose the same restriction on~$R\omega'$ for all the radii, provided we can restrict~$\rho y'$ simultaneously for all the ratios~$\rho$.

We shall impose these conditions modulo~$\Z^n$ after a common dilation. Write~$\pi:\R^n\to\mathbb T^n=\R^n/\Z^n$ for the quotient map, $[v]=\pi(v)$ for~$v\in\R^n$, and give~$\mathbb T^n$ Lebesgue measure of mass one. We first construct a function~$H_0$ concentrated where each~$[\rho z]$ is close to zero. Averaging its translates over a unit cube enlarges the box for~$[\rho z]$ by~$\rho$ in each coordinate. We shall see in~\eqref{eq:angular-factor} why this averaging is useful.

\begin{lemma}\label{lem:weight}
Let~$0<\tau\le1$ and let~$\mathcal D\subset[\tau,1]$ be a nonempty finite set. There exist bounded smooth functions~$H_0,w:\R^n\to[0,\infty)$ such that
\begin{align}
 w(z)&=\int_{[0,1]^n} H_0(z-t)\,dt\,,\label{eq:average-weight}\\
 [\rho z]&\in \pi([-\tau,\rho+\tau]^n)
               \qquad(z\in\supp w,\ \rho\in\mathcal D)\,.\label{eq:weight-support}
\end{align}
For each~$G\in L^1(\R^n)$ and each~$\Psi\in\{H_0,w\}$,
\begin{equation}\label{eq:weight-mean}
 \sup_{v\in\R^n}\left|
 \int_{\R^n}G(u)\Psi(v-ju)\,du-\int_{\R^n}G(u)\,du
 \right|\longrightarrow0 \quad\text{as }j\to\infty,\ j\in\N\,.
\end{equation}
The bounds on~$H_0,w$ may depend on~$\mathcal D$ and~$\tau$.
\end{lemma}

\begin{proof}
We normalize a product of periodic functions by its constant Fourier coefficient. Since the ratios~$\rho\in\mathcal D$ may satisfy integer relations, several terms in the product can contribute to this coefficient.

Let~$\chi:\mathbb T^n\to[0,\infty)$ be smooth, nonzero and supported in~$\pi((-\tau/4,\tau/4)^n)$. With~$\widetilde\chi(v)=\chi(-v)$ we put~$\phi=\chi*\widetilde\chi$, where convolution is on~$\mathbb T^n$. Then~$\phi\ge0$, $\supp\phi\subseteq\pi([-\tau/2,\tau/2]^n)$, and
\begin{equation*}
 \widehat\phi(k)=|\widehat\chi(k)|^2\,,\qquad
 \sum_{k\in\Z^n}|\widehat\chi(k)|^2=\|\chi\|_2^2<\infty\,.
\end{equation*}
Here we use the characters~$v\mapsto e^{2\pi i k\cdot v}$, $k\in\Z^n$, and Parseval's identity. For~$\mathbf k=(k_\rho)_{\rho\in\mathcal D}\in(\Z^n)^{\mathcal D}$ define
\begin{equation*}
 a_{\mathbf k}=\prod_{\rho\in\mathcal D}|\widehat\chi(k_\rho)|^2\,,\qquad
 \xi_{\mathbf k}=\sum_{\rho\in\mathcal D}\rho k_\rho\,.
\end{equation*}
Multiplying the absolutely convergent Fourier series for~$\phi([\rho z])$, we obtain
\begin{equation}\label{eq:fourier-weight}
 H_*(z):=\prod_{\rho\in\mathcal D}\phi([\rho z])
     =\sum_{\mathbf k}a_{\mathbf k}e^{2\pi i z\cdot\xi_{\mathbf k}}\,,\qquad
 c:=\sum_{\xi_{\mathbf k}=0}a_{\mathbf k}\,.
\end{equation}
The use of~$\chi*\widetilde\chi$ ensures that all the coefficients are nonnegative. In particular,
\begin{equation*}
 0<|\widehat\chi(0)|^{2\#\mathcal D}\le c
    \le\sum_{\mathbf k}a_{\mathbf k}=\|\chi\|_2^{2\#\mathcal D}<\infty\,.
\end{equation*}

We take~$H_0=H_*/c$ and define~$w$ by~\eqref{eq:average-weight}. Both functions are smooth, bounded and nonnegative. If~$w(z)>0$, then~$H_0(z-t)>0$ for some~$t\in[0,1]^n$. For each~$\rho\in\mathcal D$ we have
\begin{equation*}
 [\rho z]=[\rho(z-t)]+[\rho t]\in\pi([-\tau/2,\rho+\tau/2]^n)\,.
\end{equation*}
Taking closures proves~\eqref{eq:weight-support}.

To prove~\eqref{eq:weight-mean}, let~$\widehat G(\xi)=\int_{\R^n}G(u)e^{-2\pi i u\cdot\xi}\,du$ for~$\xi\in\R^n$. The terms with~$\xi_{\mathbf k}=0$ in~\eqref{eq:fourier-weight} contribute exactly~$\int G$ after division by~$c$. Thus
\begin{equation*}
 \sup_{v\in\R^n}\left|\int_{\R^n}G(u)H_0(v-ju)\,du-\int_{\R^n}G(u)\,du\right|
 \le \frac1c\sum_{\xi_{\mathbf k}\ne0}a_{\mathbf k}|\widehat G(j\xi_{\mathbf k})|\,.
\end{equation*}
For each fixed~$\xi_{\mathbf k}\ne0$ the Riemann--Lebesgue lemma gives~$\widehat G(j\xi_{\mathbf k})\to0$. Even if such frequencies accumulate at zero, the majorant~$a_{\mathbf k}\|G\|_1/c$ is summable. This proves~\eqref{eq:weight-mean} for~$H_0$. The same bound holds for~$w$ by averaging in~$t\in[0,1]^n$ with~$v-t$ in place of~$v$.
\end{proof}

\subsection{A common set of directions for several radii}

For a large integer~$j$ we restrict~$[jR\omega']$ to a cube of measure~$\beta=\tau^n$ and multiply the density at~$y$ by~$w(jy')$. For~$s=R/\rho$ this confines~$[j\rho x']$ to a box of measure at most~$4^n\rho^n$. We must estimate the square integral of the average on this smaller set and also control the change in averages over directions chosen earlier.

\begin{lemma}\label{lem:select}
Fix~$R>0$, $0<\tau\le1$ and put~$\beta=\tau^n$. Let~$\Scal\subset[8,\infty)$ be finite and let~$\mathcal B$ be a nonempty subset of~$\Scal\cap[R,R/\tau]$. Let~$g$ be a probability density in~$B$, let~$V$ be admissible and let~$\mathcal W$ be a finite family of admissible sets.

For every~$\varepsilon>0$ there exist a probability density~$h$ in~$B$ and an admissible~$P\subseteq V$ such that
\begin{align}
 \supp h&\subseteq\supp g\,,\qquad
                |\sigma(P)-\beta\sigma(V)|<\varepsilon\,,\label{eq:select-mass}\\
 |E_s(h,W)-E_s(g,W)|&<\varepsilon
                      \qquad(s\in\Scal,\ W\in\mathcal W)\,.\label{eq:select-old}
\end{align}
For each~$s\in\mathcal B$, with~$\rho=R/s$, we have
\begin{align}
 |\mathcal K_s(h,P)|&\le 4^n\rho^n|\mathcal K_s(g,V)|+\varepsilon\,,\label{eq:select-volume}\\
 E_s(h,P)&\le 4^n\rho^{-n}\beta^2 E_s(g,V)+\varepsilon\,.\label{eq:select-energy}
\end{align}
\end{lemma}

\begin{proof}
The same set~$P$ must serve for every~$s\in\mathcal B$. For~$y\in\R^d$, $\omega\in V$, $x=y+s\omega$ and~$\rho=R/s$, we use the identity
\begin{equation}\label{eq:phase}
 [j\rho x']=[\rho j y']+[jR\omega']\qquad(j\in\N)\,.
\end{equation}
Since~$[jR\omega']$ is independent of~$s$, we can impose a single condition on the directions~$\omega$. We must then restrict~$[\rho j y']$ simultaneously for all the ratios~$\rho$. The resulting restriction on~$[j\rho x']$ will enter both~\eqref{eq:select-volume} and~\eqref{eq:select-energy}.

Let~$H_0,w$ be the functions given by Lemma~\ref{lem:weight} for~$\mathcal D=\{R/s:s\in\mathcal B\}$, and let~$I=\pi([0,\tau]^n)$, so that~$|I|=\beta$. For~$j\in\N$ we put
\begin{equation}\label{eq:periodic-set}
 \begin{aligned}
 c_j&=\int_{\R^d}g(y)w(jy')\,dy\,,\qquad
 h_j(y)=c_j^{-1}g(y)w(jy')\,,\\
 P_j&=\{\omega\in V:[jR\omega']\in I\}\,,
 \end{aligned}
\end{equation}
where~$h_j$ is defined for~$c_j>0$. Applying~\eqref{eq:weight-mean} with~$v=0$ and~$G(u)=\int_\R g(-u,y_d)\,dy_d$ gives~$c_j\to1$. Thus for all sufficiently large~$j$, $h_j$ is a probability density with~$\supp h_j\subseteq\supp g$.

On~$\Theta$ we can use the first~$n$ coordinates of~$\omega$ as variables. We have
\begin{equation}\label{eq:angular-coordinate}
 \omega=(\omega',\sqrt{1-|\omega'|^2})\,,\qquad
 d\sigma(\omega)=\frac{d\omega'}{b_d\omega_d}\,,\qquad
 \omega_d\ge 1/\sqrt d\,.
\end{equation}
The set~$P_j$ is compact. Apart from~$\partial V$, its boundary lies in finitely many sections of the sphere by coordinate hyperplanes of the form~$\omega_i=c$, $1\le i\le n$. These sections have measure zero by~\eqref{eq:angular-coordinate}, so~$P_j$ is admissible.

For a box~$J\subseteq\mathbb T^n$ and~$G\in L^1(\R^n)$ we shall use the elementary limit
\begin{equation}\label{eq:periodic-mean}
 \int_{\R^n}G(v)\ind_J([jv])\,dv
 \longrightarrow |J|\int_{\R^n}G(v)\,dv\,.
\end{equation}
For the indicator of a bounded rectangle, tile~$\R^n$ by cubes of side~$1/j$. Each cube contained in the rectangle contributes~$j^{-n}|J|$, and the cubes meeting its boundary have total volume tending to zero. The general case follows by approximation in~$L^1$, since~$|\ind_J|\le1$. By~\eqref{eq:angular-coordinate}, the image of~$\ind_V\,d\sigma$ under~$\omega\mapsto R\omega'$ has an integrable density. Applying~\eqref{eq:periodic-mean} to this density gives~$\sigma(P_j)\to\beta\sigma(V)$.

This proves~\eqref{eq:select-mass} for all sufficiently large~$j$. To verify~\eqref{eq:select-old}, we first consider averages over a fixed admissible set~$W$. For~$s\in\Scal$ and~$x\in\R^d$, the substitution~$u=s\omega'$ in~\eqref{eq:angular-coordinate} gives a function~$G_{x,s,W}:\R^n\to[0,\infty)$ defined by
\begin{equation*}
 G_{x,s,W}(u)=\frac{g(x-s\omega)}{b_d s^n\omega_d}
 \quad\text{if }u=s\omega'\text{ for some }\omega\in W\,,
\end{equation*}
and zero elsewhere. Thus~$\int_{\R^n}G_{x,s,W}=A_s^Wg(x)$. By~\eqref{eq:weight-mean},
\begin{equation}\label{eq:fixed-convergence}
 A_s^W h_j(x)=\frac1{c_j}\int_{\R^n}G_{x,s,W}(u)w(jx'-ju)\,du
 \longrightarrow A_s^Wg(x)\,.
\end{equation}
Here the uniformity in~$v$ in~\eqref{eq:weight-mean} allows us to take~$v=jx'$. For large~$j$ we have~$0\le A_s^W h_j\le2\|w\|_\infty A_s^Wg$, and~$A_s^Wg\in L^2(\R^d)$. Dominated convergence gives convergence in~$L^2$ in~\eqref{eq:fixed-convergence}, and hence~$E_s(h_j,W)\to E_s(g,W)$.

We now turn to~\eqref{eq:select-volume} and~\eqref{eq:select-energy}, where the set of directions~$P_j$ varies with~$j$. Fix~$s\in\mathcal B$ and put~$\rho=R/s\in[\tau,1]$. For~$y\in\supp h_j$ we have~$jy'\in\supp w$. If also~$\omega\in P_j$ and~$x=y+s\omega$, then by~\eqref{eq:phase} and~\eqref{eq:weight-support},
\begin{equation*}
 [j\rho x']\in S_\rho:=\pi([-\tau,\rho+2\tau]^n)\,,\qquad
 |S_\rho|\le(\rho+3\tau)^n\le4^n\rho^n\,.
\end{equation*}
In particular,
\begin{equation}\label{eq:small-image}
 \mathcal K_s(h_j,P_j)\subseteq
 \mathcal K_s(g,V)\cap\{x:[j\rho x']\in S_\rho\}\,.
\end{equation}
The set~$\mathcal K_s(g,V)$ is compact and independent of~$j$. Integrating its indicator first in~$x_d$ and applying~\eqref{eq:periodic-mean} with~$v=\rho x'$, we obtain
\begin{equation*}
 \limsup_{j\to\infty}|\mathcal K_s(h_j,P_j)|
 \le |S_\rho|\,|\mathcal K_s(g,V)|\le 4^n\rho^n|\mathcal K_s(g,V)|\,.
\end{equation*}

It remains to prove~\eqref{eq:select-energy}. We use~\eqref{eq:small-image} once more, this time to restrict the region of integration in the~$L^2$ norm. Writing~$T=A_s^Vg$ and~$T_j=A_s^{P_j}h_j$, we claim that
\begin{equation}\label{eq:select-l2-lim}
 \limsup_{j\to\infty}\|T_j\|_2^2
 \le \rho^{-2n}\beta^2 |S_\rho|\,\|T\|_2^2\,.
\end{equation}
To see where the factor~$|S_\rho|$ enters, let~$e_j=(T_j-\rho^{-n}\beta T)_+$, with~$a_+=\max\{a,0\}$ for~$a\in\R$. By~\eqref{eq:small-image}, $T_j$ vanishes unless~$[j\rho x']\in S_\rho$. Hence
\begin{align*}
 0\le T_j(x)&\le\rho^{-n}\beta\ind_{S_\rho}([j\rho x'])T(x)+e_j(x)\,,\\
 \|T_j\|_2&\le\rho^{-n}\beta
 \left(\int_{\R^d}\ind_{S_\rho}([j\rho x'])T(x)^2\,dx\right)^{1/2}+\|e_j\|_2\,.
\end{align*}
The integral in parentheses tends to~$|S_\rho|\|T\|_2^2$ by~\eqref{eq:periodic-mean}. Also~$0\le e_j\le T_j\le2\|w\|_\infty T$ for large~$j$. By dominated convergence, it therefore suffices to prove
\begin{equation*}
 \limsup_{j\to\infty}T_j(x)\le\rho^{-n}\beta T(x)\qquad(x\in\R^d)\,.
\end{equation*}

For fixed~$x$ let~$G=G_{x,s,V}$. In the variables~$u=s\omega'$ the condition on~$\omega\in V$ in~\eqref{eq:periodic-set} is~$[j\rho u]\in I$. Since this condition varies with~$j$, we cannot apply~\eqref{eq:weight-mean} directly to~$G(u)\ind_I([j\rho u])$. Instead we write out the average defining~$w$ and change variables to~$v=u+t/j$. We obtain
\begin{align}
 c_j T_j(x)
 &=\int_{[0,1]^n}\int_{\R^n}
 G(u)H_0(jx'-ju-t)\ind_I([j\rho u])\,du\,dt \notag\\
 &=\int_{[0,1]^n}\int_{\R^n}
 G(v-t/j)H_0(jx'-jv)\ind_I([j\rho v-\rho t])\,dv\,dt\,.\label{eq:shift}
\end{align}
Now~$H_0(jx'-jv)$ is independent of~$t$. Replacing~$G(v-t/j)$ by~$G(v)$ in~\eqref{eq:shift} incurs an error of absolute value at most
\begin{equation*}
 \|H_0\|_\infty\sup_{|h|\le\sqrt n/j}\|G(\cdot-h)-G\|_{L^1(\R^n)}
 \longrightarrow0
\end{equation*}
by continuity of translations in~$L^1$. For each~$v\in\R^n$ we have
\begin{equation}\label{eq:angular-factor}
 \int_{[0,1]^n}\ind_I([j\rho v-\rho t])\,dt
 =\rho^{-n}\int_{[0,\rho]^n}\ind_I([j\rho v-z])\,dz
 \le\rho^{-n}\beta\,,
\end{equation}
since~$[0,\rho]^n\subseteq[0,1]^n$ and the integral over the unit cube is~$|I|$. Using~$G,H_0\ge0$ and~$c_j\to1$, we conclude from~\eqref{eq:shift} that
\begin{align*}
 \limsup_{j\to\infty}T_j(x)
 &\le \rho^{-n}\beta\lim_{j\to\infty}\int_{\R^n}G(v)H_0(jx'-jv)\,dv\\
 &=\rho^{-n}\beta\int_{\R^n}G(v)\,dv=\rho^{-n}\beta T(x)\,,
\end{align*}
where we used~\eqref{eq:weight-mean} for the fixed function~$G$. This proves~$\|e_j\|_2\to0$ and hence~\eqref{eq:select-l2-lim}.

Multiplying~\eqref{eq:select-l2-lim} by~$s^n$ and using~$|S_\rho|\le4^n\rho^n$ gives
\begin{equation*}
 \limsup_{j\to\infty} E_s(h_j,P_j)\le4^n\rho^{-n}\beta^2 E_s(g,V)\,.
\end{equation*}
Since~$\Scal$ and~$\mathcal W$ are finite, we can choose a single~$j$ so large that~\eqref{eq:select-mass}--\eqref{eq:select-energy} all hold for~$h=h_j$ and~$P=P_j$.
\end{proof}

\subsection{Concentration inside the support of a density}

To apply Lemma~\ref{lem:criterion} after the selection, suppose that~$\sigma(V)$ is bounded below by a positive constant depending only on~$d$. For~$s=R/\rho$ we want~$|\mathcal K_s(h,P)|\lesssim_d\beta$ and~$E_s(h,P)\lesssim_d\beta s^n$. In view of~\eqref{eq:select-volume} and~\eqref{eq:select-energy}, it would suffice to have
\begin{equation*}
 |\mathcal K_s(g,V)|\lesssim_d\frac{s^n}{\Gamma}\,,\qquad
 E_s(g,V)\lesssim_d\Gamma\,,\qquad \Gamma=\frac{R^n}{\beta}\,.
\end{equation*}
Indeed, $\rho^n s^n/\Gamma=\beta$ and~$\rho^{-n}\beta^2\Gamma=\beta s^n$.

We shall obtain~$g$ by concentrating a given density~$f$ on a smaller set. The following proposition gives the required volume bound and estimates the \emph{increase} in~$E_s$. The sets~$P_1,\ldots,P_J$ consist of directions already chosen for other radii. On these sets we need the increase to be arbitrarily small.

\begin{proposition}\label{prop:replace}
There exists~$C_1\ge1$ depending only on~$d$ with the following property. Let~$f$ be a probability density in~$B$ and let~$U,P_1,\ldots,P_J$ be pairwise disjoint admissible sets, where~$J\ge0$ is an integer. For every finite~$\Scal\subset[8,\infty)$ and every~$\Gamma,\varepsilon>0$, there exist a probability density~$g$ in~$B$ and admissible subsets~$V\subseteq U$ and~$P_b^-\subseteq P_b$, $1\le b\le J$, such that
\begin{equation}\label{eq:replace-support}
 \supp g\subseteq\supp f\,,\qquad
 \sigma(U\setminus V)+\sum_{b=1}^J \sigma(P_b\setminus P_b^-)<\varepsilon\,.
\end{equation}
For every~$s\in\Scal$ these choices satisfy
\begin{align}
 E_s(g,P_b^-)&\le E_s(f,P_b)+\varepsilon &&(1\le b\le J)\,,\label{eq:replace-old}\\
 E_s(g,V)&\le E_s(f,U)+C_1\Gamma+\varepsilon\,,\label{eq:replace-energy}\\
 |\mathcal K_s(g,V)|&\le C_1s^n/\Gamma+\varepsilon\,.\label{eq:replace-volume}
\end{align}
\end{proposition}

In~\eqref{eq:replace-energy} the coefficient of~$E_s(f,U)$ is one. At each application of Proposition~\ref{prop:replace} the upper bound for~$E_s$ on the unused directions therefore increases by at most~$C_1\Gamma+\varepsilon$. On each earlier set~$P_b$ the increase is at most~$\varepsilon$ after discarding a small set of directions, by~\eqref{eq:replace-old}. Moreover, $\mathcal K_s(g,P_b^-)\subseteq\mathcal K_s(f,P_b)$ by~\eqref{eq:replace-support}.

To prove Proposition~\ref{prop:replace}, we shall take~$g$ to be an average of small dilates of random densities with centers chosen according to~$f$. At the scale of each dilate, a sphere is nearly flat. This leads us to study projections onto the normal line in Section~\ref{sec:tree}. We return to spherical averages in Section~\ref{sec:replacement}.
\section{Line projections of random densities}\label{sec:tree}

The projection estimates needed for Proposition~\ref{prop:replace} are stated in Lemma~\ref{lem:angular} below. We seek a single random density with two properties. In the directions still available we need short projections of its support, to obtain the volume bound~\eqref{eq:replace-volume}. In the directions chosen earlier we need a smaller bound for the square integral of the projected density, to keep the increase in~\eqref{eq:replace-old} small. Both estimates will be in expectation.

The construction rests on a geometric observation. Place several small sets along a segment of bounded length and project them onto a line nearly perpendicular to the segment. The projected sets lie in a short interval. Their overlaps reduce the length of the union and contribute to the square integral of the projected density. We first estimate both effects for a randomly chosen segment. We then choose the distribution of the segment to distinguish the two sets of directions.

\subsection{A random construction and its projection estimates}

Since we shall argue by induction on the dimension in Subsection~\ref{sec:sections}, we work in~$\R^m$ for any integer~$m\ge2$. Fix~$X\in\R^m\setminus\{0\}$. For~$u\in L^1(\R^m)$ denote by~$R_X u\in L^1(\R)$ the density of the image of~$u(z)\,dz$ under~$z\mapsto X\cdot z$. For a compact set~$F\subset\R^m$ write~$L_X(F)$ for the length of its image under the same map. Thus
\begin{equation}\label{eq:projection}
 R_X u(t)=\frac1{|X|}\int_{X^\perp}u\left(\frac{tX}{|X|^2}+v\right)\,dv\,,
 \qquad L_X(F)=|\{X\cdot z:z\in F\}|\,,
\end{equation}
where~$dv$ is Euclidean measure on~$X^\perp$. For~$u\in C_c^\infty(\R^m)$ we use the continuous representative in~\eqref{eq:projection}. We allow~$1\le|X|\le\sqrt m$ in order to treat both unit vectors and vectors~$X=(x,1)$ with~$x\in[-1,1]^{m-1}$.

Let~$V$ be a random vector in~$\R^m$ with a nonnegative density~$\rho\in C_c^\infty(B(0,8))$ of integral one. We shall place the small sets near the segment~$\{tV:-1\le t\le1\}$. Its projection has length~$2|X\cdot V|$. Write
\begin{equation}\label{eq:zero-section}
 k_X=R_X\rho\,,\qquad
 D_\rho=1+\sup_{1\le|X|\le\sqrt m}\|k_X'\|_\infty\,.
\end{equation}
The quantity~$D_\rho$ is finite, since differentiation under the integral in~\eqref{eq:projection} gives~$\|k_X'\|_\infty\le |B^{m-1}(0,8)|\,\|\nabla\rho\|_\infty/|X|^2$. Here~$B^{m-1}(0,8)$ is the ball of radius~$8$ in~$\R^{m-1}$. The probability of a short projection is determined to first order by the central section~$k_X(0)$. Indeed, for~$h>0$,
\begin{equation*}
 \left|\Prob(|X\cdot V|\le h)-2h k_X(0)\right|
 \le \int_{-h}^h |k_X(t)-k_X(0)|\,dt\le D_\rho h^2\,.
\end{equation*}

For a smooth probability density~$u$ of compact support, Cauchy--Schwarz gives
\begin{equation*}
 1=\left(\int_\R R_Xu(t)\,dt\right)^2
 \le L_X(\supp u)\,\|R_Xu\|_2^2\,.
\end{equation*}
Thus a short projection necessarily entails a large square integral. In directions where~$k_X(0)$ is bounded above and below by positive constants, we shall obtain bounds of orders~$(H\log H)^{-1}$ and~$H\log H$ for the respective expectations as~$H\to\infty$. The dependence on~$k_X(0)$ will allow us to distinguish different sets of directions.

\begin{lemma}\label{lem:tree}
Let~$m\ge2$ be an integer and let~$\rho\in C_c^\infty(B(0,8))$ be a probability density in~$\R^m$. Define~$k_X,D_\rho$ by~\eqref{eq:zero-section}. For each integer~$H\ge4$ there is a random nonnegative probability density~$u_H\in C_c^\infty(B(0,16))$ in~$\R^m$ such that
\begin{equation}\label{eq:tree-energy}
 \E\|R_X u_H\|_2^2\le C_m H\big(D_\rho+k_X(0)\log H\big)
 \qquad(1\le |X|\le\sqrt m)\,.
\end{equation}
For each~$\tau>0$ there exists~$H_0=H_0(m,D_\rho,\tau)\ge4$ such that for every integer~$H\ge H_0$ the same random density satisfies
\begin{equation}\label{eq:tree-length}
 \E L_X(\supp u_H)\le\frac{C_m}{\tau H\log H}
 \qquad(1\le |X|\le\sqrt m,\ k_X(0)\ge\tau)\,.
\end{equation}
Here~$C_m$ depends only on~$m$, and~$\|u_H\|_\infty$ has a deterministic upper bound depending only on~$H$ and~$m$.
\end{lemma}

\begin{proof}
We construct~$u_H$ in~$H$ stages. At each stage we take~$H$ independent copies of the preceding density and reduce both their scale and their mass by a factor of~$H$. Before accounting for overlaps, this preserves the sum of the projected lengths and the sum of the square integrals in expectation. We estimate the cross terms in the square integral first. We then show that the overlaps reduce the expected length by enough to give~\eqref{eq:tree-length}.

We start with a nonnegative~$u_0\in C_c^\infty(B(0,1))$ of integral one, fixed once for each~$m$. Suppose that the distribution of~$u_j$ has been defined for some integer~$0\le j<H$. We take independent copies~$u_j^{(1)},\ldots,u_j^{(H)}$ of~$u_j$. Independently of these copies, we choose a single vector~$V$ with density~$\rho$ and put
\begin{equation*}
 Z_b=T_bV+H^{-1}Y_b\qquad(1\le b\le H)\,,
\end{equation*}
where the~$T_b$ are uniform on~$[-1,1]$ and the~$Y_b$ are uniform in the unit ball of~$\R^m$. All the~$T_b,Y_b$ are mutually independent and independent of~$V$ and the copies. In particular, the centers~$Z_b$ are independent \emph{conditional on~$V$}. For~$z\in\R^m$ we define
\begin{equation}\label{eq:tree-construction}
 u_{j+1}(z)=\frac1H\sum_{b=1}^H H^m u_j^{(b)}\big(H(z-Z_b)\big)\,.
\end{equation}
Each application of~\eqref{eq:tree-construction} uses a fresh vector~$V$. The same random function~$u_H$ will be projected in all directions~$X$.

Every~$u_j$ is smooth, nonnegative and of integral one. Since~$|Z_b|\le8+1/H$ and~$8+1/H+16/H<16$, induction gives
\begin{equation*}
 \supp u_j\subset B(0,16)\,,\qquad
 \|u_j\|_\infty\le H^{mj}\|u_0\|_\infty\qquad(0\le j\le H)\,.
\end{equation*}
By nonnegativity, $\supp u_j$ is a finite union of translates of~$H^{-j}\supp u_0$. The projected compact sets vary continuously in the Hausdorff metric with~$X$ and the translation parameters. In particular the distance from~$t\in\R$ to the projected set is continuous in these variables and~$t$. Its zero set is measurable, so the projected lengths are measurable as well.

Fix~$X\in\R^m$ with~$1\le|X|\le\sqrt m$. Conditional on~$V=v$, let~$\kappa_{X,v}:\R\to[0,\infty)$ be the density of~$X\cdot Z_b$ and put~$w(v)=|X\cdot v|+H^{-1}$. We have
\begin{equation}\label{eq:kernel-width}
 \supp\kappa_{X,v}\subseteq
 \left[-|X\cdot v|-\frac{\sqrt m}{H},\,|X\cdot v|+\frac{\sqrt m}{H}\right],
 \qquad
 \|\kappa_{X,v}\|_\infty\le\frac{C_m}{w(v)}\,.
\end{equation}
In fact, the density of~$X\cdot Y_b$ is bounded by~$C_m$ by slicing the unit ball perpendicular to~$X$. The density of~$H^{-1}X\cdot Y_b$ is therefore bounded by~$C_mH$. Convolution with the law of~$T_b(X\cdot v)$ preserves this bound. When~$X\cdot v\ne0$, the uniform density of~$T_b(X\cdot v)$ gives the further bound~$1/(2|X\cdot v|)$. Taking the smaller of the available bounds gives~\eqref{eq:kernel-width}.

\emph{The square integral of the projected density.}
For~$0\le j\le H$ let~$e_j=\E\|R_Xu_j\|_2^2$. To estimate~$e_{j+1}-e_j$, observe that
\begin{equation}\label{eq:tree-projection}
 R_X u_{j+1}(t)=\sum_{b=1}^H
 (R_Xu_j^{(b)})\big(H(t-X\cdot Z_b)\big)\,.
\end{equation}
Indeed, each summand in~\eqref{eq:tree-construction} has mass~$1/H$ and its projection is compressed by~$1/H$ on the line. Equivalently, the change of variables in~$X^\perp$ in~\eqref{eq:projection} contributes~$H^{-(m-1)}$, which cancels~$H^{m-1}$ in~\eqref{eq:tree-construction}.

Let~$q_j(t)=\E[(R_Xu_j)(Ht)]$ for~$t\in\R$. Conditional on~$V=v$, the summands in~\eqref{eq:tree-projection} are independent and have common mean~$\kappa_{X,v}*q_j$. On squaring and integrating we obtain
\begin{align*}
 \E\big[\|R_Xu_{j+1}\|_2^2\mid V=v\big]
 &=\sum_{b=1}^H\frac1H\,\E\|R_Xu_j^{(b)}\|_2^2
   +H(H-1)\|\kappa_{X,v}*q_j\|_2^2\\
 &=e_j+H(H-1)\|\kappa_{X,v}*q_j\|_2^2\,.
\end{align*}
Since~$\|q_j\|_1=1/H$ and~$\|\kappa_{X,v}\|_1=1$, Young's inequality and~\eqref{eq:kernel-width} give
\begin{equation*}
 H(H-1)\|\kappa_{X,v}*q_j\|_2^2
 \le H(H-1)\|q_j\|_1^2\|\kappa_{X,v}\|_2^2
 \le \|\kappa_{X,v}\|_\infty\le\frac{C_m}{w(v)}\,.
\end{equation*}
Averaging in~$v$ and recalling that~$X\cdot V$ has density~$k_X$, we find
\begin{align*}
 e_{j+1}-e_j
 &\le C_m\int_\R\frac{k_X(t)}{|t|+H^{-1}}\,dt\\
 &\le C_m\left(1+2\int_0^1\frac{k_X(0)+D_\rho t}{t+H^{-1}}\,dt\right)\\
 &\le C_m'\big(D_\rho+k_X(0)\log H\big)\,.
\end{align*}
Here the integral over~$|t|>1$ is at most~$\int k_X=1$, and~$\int_0^1(t+H^{-1})^{-1}\,dt=\log(1+H)$. Since~$e_0\le\|R_Xu_0\|_\infty\le |B^{m-1}(0,1)|\|u_0\|_\infty$, summation over~$0\le j<H$ proves~\eqref{eq:tree-energy}.

\emph{The expected length of the projection.}
Let~$s_j=\E L_X(\supp u_j)$ for~$0\le j\le H$. We have~$0<s_j\le32\sqrt m$, since every~$u_j$ is continuous, has integral one and is supported in~$B(0,16)$. We estimate the decrease from~$s_j$ to~$s_{j+1}$ by comparing the sum of the projected lengths in~\eqref{eq:tree-construction} with the length of their union.

For fixed~$j<H$, let~$P_v(t)$ be the conditional probability, given~$V=v$, that~$t\in\R$ belongs to the projection of~$Z_1+H^{-1}\supp u_j^{(1)}$. By translation invariance and scaling,
\begin{equation*}
 \int_\R P_v(t)\,dt=\frac{s_j}{H}\,,\qquad
 \supp P_v\subseteq
 \left[-|X\cdot v|-\frac{17\sqrt m}{H},\,|X\cdot v|+\frac{17\sqrt m}{H}\right]\,.
\end{equation*}
The support inclusion follows from~\eqref{eq:kernel-width} and~$\supp u_j^{(1)}\subset B(0,16)$. Conditional independence gives probability~$(1-P_v(t))^H$ that all~$H$ projections miss~$t$. Thus
\begin{equation}\label{eq:overlap}
 s_j-\E\big[L_X(\supp u_{j+1})\mid V=v\big]
 =\int_\R\big(HP_v(t)-1+(1-P_v(t))^H\big)\,dt\,.
\end{equation}
For~$0\le z\le1$ we have
\begin{align*}
 Hz-1+(1-z)^H
 &=H\int_0^z\big(1-(1-t)^{H-1}\big)\,dt\\
 &\ge\frac{Hz}{2}\big(1-e^{-(H-1)z/2}\big)
 \ge c\,\frac{(Hz)^2}{1+Hz}\,,
\end{align*}
where we integrated over~$[z/2,z]$ and used~$1-e^{-u}\ge u/(1+u)$ for~$u\ge0$. To integrate this bound with~$z=P_v(t)$, we use Cauchy--Schwarz on~$\supp P_v$ in the form
\begin{equation*}
 s_j^2=\left(\int_\R HP_v(t)\,dt\right)^2
 \le \left(\int_\R\frac{(HP_v(t))^2}{1+HP_v(t)}\,dt\right)
 \big(|\supp P_v|+s_j\big)\,.
\end{equation*}
Since~$|\supp P_v|\le C_m w(v)$, the loss of length in~\eqref{eq:overlap} is at least~$c_m s_j^2/(w(v)+s_j)$. Averaging over~$V$ gives~$s_{j+1}\le s_j$ and
\begin{equation}\label{eq:reciprocal}
 \frac1{s_{j+1}}-\frac1{s_j}
 \ge \frac{s_j-s_{j+1}}{s_j^2}
 \ge c_m\int_\R\frac{k_X(t)}{|t|+H^{-1}+s_j}\,dt\,.
\end{equation}

To obtain the factor~$\log H$ in~\eqref{eq:tree-length}, we use~\eqref{eq:reciprocal} twice. The term~$s_j$ in the denominator may initially be much larger than~$H^{-1}$. We first show that after half the stages it is at most a constant times~$H^{-1}$. Indeed, $|X\cdot V|\le8\sqrt m$ and~$s_j\le32\sqrt m$, so the integral in~\eqref{eq:reciprocal} is at least~$(40\sqrt m+1)^{-1}$. Summing~\eqref{eq:reciprocal} from~$0$ to~$j-1$ gives
\begin{equation*}
 \frac1{s_j}\ge\frac1{s_0}+c_m' j\,,\qquad
 s_j\le\frac{C_m}{H}\quad\text{for }\lceil H/2\rceil\le j\le H\,.
\end{equation*}

For the remaining stages we can therefore replace~$H^{-1}+s_j$ in the denominator by its upper bound~$(1+C_m)/H$. Suppose now that~$k_X(0)\ge\tau>0$. For~$|t|\le a_0=\min\{1,\tau/(2D_\rho)\}$ we have~$k_X(t)\ge\tau/2$. Hence, for~$\lceil H/2\rceil\le j<H$,
\begin{align*}
 \int_\R\frac{k_X(t)}{|t|+H^{-1}+s_j}\,dt
 &\ge \tau\int_0^{a_0}\frac{dt}{t+(1+C_m)/H}\\
 &=\tau\log\left(1+\frac{a_0 H}{1+C_m}\right)
 \ge \frac{\tau}{2}\log H
\end{align*}
as soon as~$H\ge ((1+C_m)/a_0)^2$. This choice is uniform in~$X$. Summing~\eqref{eq:reciprocal} over the last~$\lfloor H/2\rfloor$ stages gives~$1/s_H\ge c_m''\tau H\log H$, which is~\eqref{eq:tree-length}.
\end{proof}

\subsection{Approximation by central hyperplane sections}\label{sec:sections}

By Lemma~\ref{lem:tree}, if~$R_X\rho(0)\ge\tau>0$, then~$\E L_X(\supp u_H)\lesssim_m(\tau H\log H)^{-1}$ for all sufficiently large~$H$. In directions where~$R_X\rho(0)$ is small we have a better bound for~$\E\|R_Xu_H\|_2^2$. We need to arrange these two conditions on prescribed, disjoint sets of directions. In the plane, specifying the direction of a line also specifies its perpendicular line. In higher dimensions a single vector is perpendicular to a whole sphere of directions. To choose~$\rho$ we shall use Lemma~\ref{lem:tree} itself, in one lower dimension.

For an integer~$m\ge2$ put~$Q_m=[-1,1]^{m-1}$. We parametrize the normals by~$X=(x,1)$ with~$x\in Q_m$ and define~$\Dcal_m:C_c^\infty(\R^m)\to C(Q_m)$ by
\begin{equation}\label{eq:central}
 \Dcal_m g(x)=R_{(x,1)}g(0)=\int_{\R^{m-1}}g(v,-x\cdot v)\,dv\,.
\end{equation}
More generally, for~$z=(v,b)\in\R^{m-1}\times\R$ the substitution~$t=x\cdot v+b$ in the last coordinate has Jacobian one. Thus
\begin{equation}\label{eq:affine}
 R_{(x,1)}g(t)=\int_{\R^{m-1}}g(v,t-x\cdot v)\,dv
 \qquad(x\in Q_m,\ t\in\R)\,.
\end{equation}
We first allow the total integral of~$g$ to vary. In this form we can prescribe~$\Dcal_mg$ up to an arbitrarily small error in measure.

\begin{lemma}\label{lem:central}
Let~$m\ge2$ be an integer. For every bounded measurable~$F:Q_m\to[0,\infty)$ and every~$\varepsilon>0$, there is a nonnegative, nonzero~$g\in C_c^\infty(B(0,8))$ in~$\R^m$ such that
\begin{equation}\label{eq:approximation}
 |\{x\in Q_m:|\Dcal_mg(x)-F(x)|>\varepsilon\}|<\varepsilon\,.
\end{equation}
\end{lemma}

\begin{proof}
We argue by induction on~$m$. The main point in passing from~$m$ to~$m+1$ is to approximate an indicator~$\ind_{A\times I}(x,t)$. For most~$x\in A$ the average of many translated projections should be nearly constant on~$I$. For most~$x\notin A$ their union should have small length.

In dimension two we extend~$F$ by zero off~$[-1,1]$ and convolve it with a nonnegative smooth approximate identity. We obtain~$h\in C_c^\infty((-2,2))$ with~$h\ge0$ and~$\|h-F\|_{L^1([-1,1])}<\varepsilon^2$. Fix a nonnegative~$\chi\in C_c^\infty((1,2))$ with~$\int\chi=1$. For~$(s,b)\in\R^2$ set
\begin{equation*}
 g(s,b)=
 \begin{cases}
  \chi(s)h(-b/s)&\text{if }s>0\,,\\
  0&\text{if }s\le0\,.
 \end{cases}
\end{equation*}
Then~$g$ is smooth, $\supp g\subset B(0,2\sqrt5)$ and
\begin{equation*}
 \Dcal_2g(x)=\int_0^\infty \chi(s)h(x)\,ds=h(x)\qquad(-1\le x\le1)\,.
\end{equation*}
Chebyshev's inequality proves~\eqref{eq:approximation}. To ensure that~$g$ is nonzero in this or any later dimension, we may add a nonnegative bump supported in~$B(e_m,1/(2\sqrt m))$, where~$e_m$ is the last coordinate vector in~$\R^m$. Indeed, for~$x\in Q_m$ the distance from~$e_m$ to~$(x,1)^\perp$ is~$1/|(x,1)|\ge1/\sqrt m$, so adding the bump leaves~$\Dcal_mg$ unchanged.

Suppose now that the lemma holds in dimension~$m$. Let~$A\subseteq Q_m$ be measurable and let~$I\subseteq[-1,1]$ be an interval of positive length. For a smooth probability density~$U$ in~$\R^m$ consider
\begin{equation}\label{eq:rectangle-goal}
 G(x,t)=|I|\,R_{(x,1)}U(-t)\qquad(x\in Q_m,\ t\in\R)\,.
\end{equation}
We shall first approximate~$\ind_A(x)\ind_I(t)$ in measure on~$Q_{m+1}$ by functions of the form~\eqref{eq:rectangle-goal}. We then realize each such~$G$ from our construction as~$\Dcal_{m+1}\widetilde g$ by a change of variables.

Notice that~$\int_\R G(x,t)\,dt=|I|$ for \emph{every}~$x$. For~$x\notin A$ we can still have~$G(x,t)=0$ except on a very short set of~$t$'s, provided we allow large values there. This is why we work with approximation in measure and why we shall prescribe large central sections on the complement of~$A$.

\emph{Projection estimates in dimension~$m$.}
Let~$0<\eta<1/4$ and~$0<\alpha<1/(32\sqrt m)$. We shall choose them small in terms of the desired accuracy. By the induction hypothesis there are a nonnegative, nonzero~$g\in C_c^\infty(B(0,8))$ and a measurable set~$Z\subseteq Q_m$ such that
\begin{equation}\label{eq:complement}
 |Z|\le\eta\,,\qquad
 |\Dcal_mg(x)-\ind_{Q_m\setminus A}(x)|\le\eta
            \quad (x\in Q_m\setminus Z)\,.
\end{equation}
Write~$M_g=\int g>0$ and~$\rho=g/M_g$. For~$X=(x,1)$,~\eqref{eq:central} and~\eqref{eq:complement} give
\begin{equation*}
 k_X(0)\le\eta/M_g\quad (x\in A\setminus Z)\,,
 \qquad k_X(0)\ge 1/(2M_g)\quad (x\in Q_m\setminus(A\cup Z))\,.
\end{equation*}
With~$g$ fixed, we can take an integer~$H\ge4$ large enough for~\eqref{eq:tree-length} with~$\tau=1/(2M_g)$ and such that
\begin{equation*}
 M_gD_\rho\le\eta\log H\,,\qquad L:=\frac{H\log H}{M_g}\ge\frac{\alpha}{\sqrt\eta}\,.
\end{equation*}
For~$x\in A\setminus Z$ the two contributions~$HD_\rho$ and~$Hk_X(0)\log H$ in~\eqref{eq:tree-energy} are then each at most~$\eta L$. For~$x\notin A\cup Z$ we can use~\eqref{eq:tree-length}. In summary, the same random density~$u_H$ satisfies
\begin{align}
 \E\|R_X u_H\|_2^2&\le C_m\eta L &&(x\in A\setminus Z)\,,\label{eq:low-energy}\\
 \E L_X(\supp u_H)&\le C_m/L &&(x\in Q_m\setminus(A\cup Z))\,.\label{eq:low-length}
\end{align}

\emph{Approximation of a rectangle by translated projections.}
Suppose that we average~$J$ independent copies of~$u_H$, each contracted by~$\alpha$ and translated in the last coordinate. Contraction multiplies a projected length by~$\alpha$ and a projected square integral by~$\alpha^{-1}$. The lengths of the~$J$ projections add as an upper bound for the length of their union, while averaging divides the variance by~$J$. By~\eqref{eq:low-energy} and~\eqref{eq:low-length}, we therefore want both~$\eta L/(J\alpha)$ and~$J\alpha/L$ to be small. We take~$J=\lceil\sqrt\eta L/\alpha\rceil$. Since~$\sqrt\eta L\ge\alpha$,
\begin{equation}\label{eq:translate-count}
 \sqrt\eta L\le J\alpha\le2\sqrt\eta L\,.
\end{equation}

Let~$u_H^{(1)},\ldots,u_H^{(J)}$ be independent copies of~$u_H$. Let~$B_1,\ldots,B_J$ be independent uniform random variables on~$I$, independent also of the copies. For~$z\in\R^m$ define
\begin{equation}\label{eq:translated}
 U(z)=\frac1J\sum_{j=1}^J\alpha^{-m}
 u_H^{(j)}\left(\frac{z+B_j e_m}{\alpha}\right)\,.
\end{equation}
This is a smooth probability density supported in~$B(0,2)$ since~$|B_j|+16\alpha<2$. As~$X=(x,1)$ satisfies~$X\cdot e_m=1$, translation by~$-B_j e_m$ shifts the projection by~$-B_j$ for every~$x$. Thus~\eqref{eq:rectangle-goal} becomes
\begin{equation*}
 G(x,t)=\frac1J\sum_{j=1}^J Y_j(x,t)\,,\qquad
 Y_j(x,t)=\frac{|I|}{\alpha}(R_Xu_H^{(j)})\left(\frac{B_j-t}{\alpha}\right)\,.
\end{equation*}

First consider~$x\in A\setminus Z$. For fixed~$t\in\R$ the conditional expectation over the translation is
\begin{equation*}
 \E\big[Y_j(x,t)\mid u_H^{(j)}\big]
 =\frac1\alpha\int_I(R_Xu_H^{(j)})\left(\frac{b-t}{\alpha}\right)\,db
 =\int_{(I-t)/\alpha} R_Xu_H^{(j)}(q)\,dq\,.
\end{equation*}
The density~$R_Xu_H^{(j)}$ has integral one and is supported in~$[-16\sqrt m,16\sqrt m]$. If~$\operatorname{dist}(t,\partial I)>16\sqrt m\,\alpha$, the interval~$(I-t)/\alpha$ either contains this support or misses it, according as~$t\in I$ or~$t\notin I$. Hence~$\E G(x,t)=\ind_I(t)$ away from these endpoint neighborhoods. For the deviation from the mean, independence gives
\begin{align}
 \E\int_\R|G(x,t)-\E G(x,t)|^2\,dt
 &=\frac1J\int_\R\Var(Y_1(x,t))\,dt \notag\\
 &\le\frac1J\,\E\int_\R|Y_1(x,t)|^2\,dt \notag\\
 &=\frac{|I|^2}{J\alpha}\E\|R_Xu_H\|_2^2
 \le C_m\sqrt\eta\,.\label{eq:translated-error}
\end{align}
We used~\eqref{eq:low-energy}, $|I|\le2$ and the lower bound on~$J\alpha$ in~\eqref{eq:translate-count}.

For~$x\in Q_m\setminus(A\cup Z)$ the desired value is zero. The set where~$G(x,\cdot)$ is positive lies in the union of the reflected projections of the supports in~\eqref{eq:translated}. Translation and reflection preserve length, so~\eqref{eq:low-length} and the upper bound on~$J\alpha$ give
\begin{equation}\label{eq:translated-support}
 \E|\{t\in\R:G(x,t)>0\}|\le J\alpha\,\E L_X(\supp u_H)
 \le 2C_m\sqrt\eta\,.
\end{equation}

To combine the estimates, fix~$\delta>0$. We discard~$Z\times[-1,1]$ and the points with~$\operatorname{dist}(t,\partial I)\le16\sqrt m\,\alpha$. Their total measure in~$Q_{m+1}$ is at most~$2\eta+64\sqrt m\,|Q_m|\alpha$. For the remaining points we use Chebyshev's inequality in~\eqref{eq:translated-error} when~$x\in A$ and~\eqref{eq:translated-support} when~$x\notin A$. Integration in~$x$ yields
\begin{equation}\label{eq:rectangle-exception}
 \begin{aligned}
 &\E\big|\{(x,t)\in Q_{m+1}:|G(x,t)-\ind_A(x)\ind_I(t)|>\delta\}\big|\\
 &\hspace{25mm}\le C_m\big(\eta+\alpha+(1+\delta^{-2})\sqrt\eta\big)\,.
 \end{aligned}
\end{equation}
Given~$\delta>0$ and~$\varepsilon'>0$, choose~$\eta,\alpha$ so that the right side of~\eqref{eq:rectangle-exception} is less than~$\varepsilon'$, and then choose~$g,H,J$ in this order. For at least one realization of~$U$ the exceptional set in~\eqref{eq:rectangle-exception} has measure less than~$\varepsilon'$.

\emph{Passage to central sections in dimension~$m+1$.}
It remains to express~$G(x,t)$ as a central section. In coordinates~$(a,s,b)\in\R^{m-1}\times\R\times\R$ the hyperplane with normal~$(x,t,1)$ is given by~$b=-x\cdot a-st$. On writing~$a=sv$ for~$s>0$, this becomes~$b/s=-x\cdot v-t$, precisely the last argument of~$U$ in~\eqref{eq:affine} at~$-t$. With~$\chi$ as in the planar case, define~$\widetilde g:\R^{m+1}\to[0,\infty)$ by
\begin{equation}\label{eq:lift}
 \widetilde g(sv,s,sb)=|I|\,\chi(s)s^{1-m}U(v,b)
 \qquad(v\in\R^{m-1},\ s>0,\ b\in\R)\,,
\end{equation}
and set~$\widetilde g=0$ for~$s\le0$. Since~$\supp\chi\subset(1,2)$ and~$\supp U\subset B(0,2)$, we have~$\widetilde g\in C_c^\infty(B(0,2\sqrt5))$. The Jacobian~$s^{m-1}$ of~$v\mapsto sv$ cancels~$s^{1-m}$ in~\eqref{eq:lift}. Consequently,
\begin{align*}
 \Dcal_{m+1}\widetilde g(x,t)
 &=\int_0^\infty\int_{\R^{m-1}}\widetilde g(a,s,-x\cdot a-st)\,da\,ds\\
 &=|I|\int_0^\infty\chi(s)\,ds\int_{\R^{m-1}}U(v,-x\cdot v-t)\,dv\\
 &=|I|\,R_{(x,1)}U(-t)=G(x,t)\,.
\end{align*}

Together with~\eqref{eq:rectangle-exception}, this identity proves~\eqref{eq:approximation} in dimension~$m+1$ for~$F=\ind_{A\times I}$. To pass to an arbitrary bounded measurable function~$F:Q_{m+1}\to[0,\infty)$, we choose a nonnegative step function
\begin{equation*}
 S=\sum_{i=1}^q c_i\ind_{A_i\times I_i}\,,\qquad
 c_i\ge0\,,\quad q\in\N\,,\qquad \|F-S\|_1<\varepsilon^2/4\,.
\end{equation*}
For instance, take averages of~$F$ on a sufficiently fine rectangular grid. The averages converge uniformly for continuous functions, and they do not increase the~$L^1$ norm, so convergence in~$L^1$ follows by density. For each~$i$ the rectangle construction gives a smooth nonnegative~$g_i$ supported in~$B(0,8)$ with
\begin{equation*}
 \left|\left\{\left|\Dcal_{m+1}g_i-\ind_{A_i\times I_i}\right|
 >\frac{\varepsilon}{2(1+\sum_{l=1}^q c_l)}\right\}\right|<\frac{\varepsilon}{2q}\,.
\end{equation*}
By linearity, outside the union of these exceptional sets the function~$g=\sum_{i=1}^q c_i g_i$ satisfies
\begin{equation*}
 |\Dcal_{m+1}g-F|
 \le\sum_{i=1}^q c_i|\Dcal_{m+1}g_i-\ind_{A_i\times I_i}|+|S-F|
 \le\varepsilon/2+|S-F|\,.
\end{equation*}
Since~$|\{|S-F|>\varepsilon/2\}|\le2\|S-F\|_1/\varepsilon<\varepsilon/2$, the total exceptional measure is less than~$\varepsilon$. If~$g=0$, we add the bump near~$e_{m+1}$ described above. This proves~\eqref{eq:approximation} in dimension~$m+1$.
\end{proof}

\subsection{Projection estimates on prescribed sets of directions}

We now combine Lemmas~\ref{lem:tree} and~\ref{lem:central} in dimension~$d$. In the application to Proposition~\ref{prop:replace}, we shall take~$A=U$ and~$D=\bigcup_{b=1}^J P_b$. On~$A$ we estimate both the projected length and the square integral. On~$D$ we need only the square integral, but with an extra factor~$\eta$. In both cases the exceptional directions are fixed before we choose a realization of the random density.

\begin{lemma}\label{lem:angular}
Let~$A,D\subseteq\Theta$ be disjoint compact sets, possibly empty. For every~$0<\eta<1/4$ there are relatively open sets~$G_A,G_D\subseteq\Theta$ with
\begin{equation}\label{eq:exceptional-directions}
 \sigma(A\setminus G_A)+\sigma(D\setminus G_D)\le C_d\eta\,,
\end{equation}
a number~$L>0$, and a random nonnegative probability density~$u\in C_c^\infty(B(0,16))$ in~$\R^d$ such that
\begin{align}
 \E\|R_\theta u\|_2^2&\le C_d L\,,\qquad
 \E L_\theta(\supp u)\le C_d/L &&(\theta\in A\cap G_A)\,,\label{eq:active-directions}\\
 \E\|R_\theta u\|_2^2&\le C_d\eta L &&(\theta\in D\cap G_D)\,.\label{eq:old-directions}
\end{align}
All constants~$C_d$ depend only on~$d$. The density has a deterministic finite~$L^\infty$ bound which may depend on~$A,D,\eta,d$.
\end{lemma}

\begin{proof}
To apply Lemma~\ref{lem:tree} we choose the law of~$V$ so that~$R_\theta\rho(0)$ is much smaller on~$D$ than on~$A$, apart from a set of small surface measure. Write~$\theta(x)=(x,1)/\sqrt{1+|x|^2}$ for~$x\in Q_d$ and apply Lemma~\ref{lem:central} to~$F(x)=\ind_A(\theta(x))$ with~$\varepsilon=\eta$. For the resulting~$g$ let
\begin{align*}
 G_A&=\{\theta(x):x\in Q_d,\ 1/2<\Dcal_d g(x)<2\}\,,\\
 G_D&=\{\theta(x):x\in Q_d,\ \Dcal_d g(x)<2\eta\}\,.
\end{align*}
These sets are relatively open by continuity. Since~$A\cap D=\varnothing$ and~$\eta<1/4$, the preimages of~$A\setminus G_A$ and~$D\setminus G_D$ are disjoint subsets of~$\{|\Dcal_dg-F|>\eta\}$. In these coordinates
\begin{equation*}
 d\sigma(\theta(x))=\frac{dx}{b_d(1+|x|^2)^{d/2}}\,.
\end{equation*}
Indeed, the Gram matrix of the parametrization is~$(1+|x|^2)^{-1}\big(\mathrm{Id}-xx^{\mathsf T}/(1+|x|^2)\big)$ and has determinant~$(1+|x|^2)^{-d}$. Now~\eqref{eq:approximation} implies~\eqref{eq:exceptional-directions}.

Put~$M_g=\int_{\R^d}g>0$ and~$\rho=g/M_g$. For~$c>0$ we have~$R_{cX}\rho(t)=c^{-1}R_X\rho(t/c)$, so
\begin{equation*}
 k_{\theta(x)}(0)=\frac{\sqrt{1+|x|^2}}{M_g}\Dcal_d g(x)\,.
\end{equation*}
It follows that
\begin{align*}
 \frac1{2M_g}\le k_\theta(0)&\le\frac{2\sqrt d}{M_g}
   &&(\theta\in G_A)\,,\\
 k_\theta(0)&\le\frac{2\sqrt d\,\eta}{M_g}
   &&(\theta\in G_D)\,.
\end{align*}
We take~$H$ large enough for~\eqref{eq:tree-length} with~$\tau=1/(2M_g)$ and for~$M_gD_\rho\le\eta\log H$. With~$L=H\log H/M_g$ and~$u=u_H$, the contribution~$HD_\rho$ in~\eqref{eq:tree-energy} is at most~$\eta L$. The bounds for~$k_\theta(0)$ now give~\eqref{eq:active-directions} and~\eqref{eq:old-directions} by Lemma~\ref{lem:tree}.
\end{proof}
\section{From projections to spherical averages}\label{sec:replacement}

To prove Proposition~\ref{prop:replace} we first relate the projection estimates of Lemma~\ref{lem:angular} to spherical averages. Suppose that a probability density is concentrated in a ball of radius~$16\delta$ about the origin. Its spherical average at radius~$s$ is supported in a shell of thickness~$32\delta$. Near~$s\theta$, with~$\theta\in S^{d-1}$, the part of the sphere meeting the ball is nearly parallel to~$\theta^\perp$. In the limit as~$\delta\downarrow0$ the variation of the average along this ray is described by the density of the projection onto~$\R\theta$.

\subsection{A single dilate}

Let~$u\in C_c^\infty(B(0,16))$ be nonnegative of integral one in~$\R^d$. For~$0<\delta<1/100$ put
\begin{equation}\label{eq:copy}
 u_\delta(z)=\delta^{-d}u(z/\delta)\qquad(z\in\R^d)\,.
\end{equation}
Recall that~$\mathcal K_s(u_\delta,W)=\supp u_\delta+sW$ and~$E_s(u_\delta,W)=s^n\|A_s^W u_\delta\|_2^2$. Translating~$u_\delta$ translates both this set and the average~$A_s^Wu_\delta$ by the same vector. We can therefore compute the volume and the square integral with the dilate centered at zero.

\begin{lemma}\label{lem:local-limit}
Fix~$s\ge8$ and an admissible set~$W$. With~$R_\theta u$ and~$L_\theta$ as in~\eqref{eq:projection},
\begin{align}
 \lim_{\delta\downarrow0}\delta E_s(u_\delta,W)
    &=\frac1{b_d}\int_W\|R_\theta u\|_2^2\,d\sigma(\theta)\,,\label{eq:one-energy}\\
 \limsup_{\delta\downarrow0}\frac{|\mathcal K_s(u_\delta,W)|}{s^n\delta}
    &\le b_d\int_W L_\theta(\supp u)\,d\sigma(\theta)\,.\label{eq:one-volume}
\end{align}
For~$0<\delta<1/100$ the expressions inside the limits on the left are bounded by~$C_d\|u\|_\infty^2$ and~$C_d$, respectively.
\end{lemma}

\begin{proof}
We first identify the limit of the rescaled average along almost every ray. This gives~\eqref{eq:one-energy} after integration in polar coordinates. To estimate the volume in~\eqref{eq:one-volume} we will need a separate argument for the sets~$\mathcal K_s(u_\delta,W)$, since convergence of functions alone need not imply convergence of their supports.

Every~$x\in\mathcal K_s(u_\delta,W)$ satisfies~$\big||x|-s\big|\le16\delta$. On this shell we use coordinates
\begin{equation*}
 x=(s+\delta t)\theta\,,\qquad -16\le t\le16\,,\quad \theta\in S^{d-1}\,.
\end{equation*}
A point~$z=x-s\omega$ in the support of~$u_\delta$ has the form~$z=\delta(\alpha\theta+v)$ with~$\alpha\in\R$, $v\in\theta^\perp$ and~$\alpha^2+|v|^2\le16^2$. The equation~$|x-z|=s$ reads
\begin{equation*}
 \big(s+\delta(t-\alpha)\big)^2+\delta^2|v|^2=s^2\,.
\end{equation*}
Since~$s+\delta(t-\alpha)\ge s-32\delta>0$, we take the positive square root and obtain
\begin{align}
 \alpha&=t+\frac{\delta|v|^2}{s+\sqrt{s^2-\delta^2|v|^2}}\,,\label{eq:positive-root}\\
 \omega(v)&=\frac{x-z}{s}
 =\sqrt{1-\delta^2|v|^2/s^2}\,\theta-\frac{\delta}{s}v\,.\label{eq:physical-direction}
\end{align}

The sphere~$|x-z|=s$ is a graph over~$\theta^\perp$ on the part in question. Its area element is
\begin{equation*}
 \delta^n\sqrt{1+|\nabla_v\alpha|^2}\,dv
 =\frac{\delta^n\,dv}{\sqrt{1-\delta^2|v|^2/s^2}}\,,
 \qquad \nabla_v\alpha=\frac{\delta v}{\sqrt{s^2-\delta^2|v|^2}}\,.
\end{equation*}
To integrate against~$d\sigma(\omega)$ we divide by~$b_ds^n$. Using~$n=d-1$ and~\eqref{eq:copy}, we get
\begin{equation}\label{eq:local-formula}
 s^n\delta\,A_s^W u_\delta((s+\delta t)\theta)
 =\frac1{b_d}\int_{\substack{v\in\theta^\perp\\|v|\le16}}
 \frac{u(\alpha\theta+v)\ind_W(\omega(v))}
      {\sqrt{1-\delta^2|v|^2/s^2}}\,dv\,.
\end{equation}
By~\eqref{eq:positive-root} and~\eqref{eq:physical-direction}, $\alpha\to t$ and~$\omega(v)\to\theta$ uniformly for~$|v|\le16$ as~$\delta\downarrow0$. If~$\theta\notin\partial W$, then~$\ind_W(\omega(v))\to\ind_W(\theta)$. The denominator in~\eqref{eq:local-formula} is bounded below by~$1/2$, so dominated convergence in~$v$ gives
\begin{equation*}
 s^n\delta\,A_s^W u_\delta((s+\delta t)\theta)
 \longrightarrow\frac{\ind_W(\theta)}{b_d}
 \int_{\theta^\perp}u(t\theta+v)\,dv
 =\frac{\ind_W(\theta)}{b_d}R_\theta u(t)\,.
\end{equation*}

For the square integral, the change of variables~$dx=b_d(s+\delta t)^n\delta\,dt\,d\sigma(\theta)$ gives
\begin{equation*}
 \delta E_s(u_\delta,W)
 =b_d\int_{S^{d-1}}\int_{-16}^{16}
 (1+\delta t/s)^n
 \big|s^n\delta\,A_s^W u_\delta((s+\delta t)\theta)\big|^2
 \,dt\,d\sigma(\theta)\,.
\end{equation*}
By~\eqref{eq:local-formula} the rescaled average is bounded by~$C_d\|u\|_\infty$. Since~$\sigma(\partial W)=0$ and~$R_\theta u$ vanishes outside~$[-16,16]$, dominated convergence gives~\eqref{eq:one-energy} with the stated uniform bound.

For the volume, the same change of variables gives
\begin{equation*}
 \frac{|\mathcal K_s(u_\delta,W)|}{s^n\delta}
 =b_d\int_{S^{d-1}}\int_{-16}^{16}
 (1+\delta t/s)^n\ind_{\mathcal K_s(u_\delta,W)}((s+\delta t)\theta)
 \,dt\,d\sigma(\theta)\,.
\end{equation*}
Fix~$(\theta,t)$ and suppose that the indicator is one along a sequence~$\delta_j\downarrow0$. Then
\begin{equation*}
 (s+\delta_j t)\theta=\delta_j w_j+s\omega_j\,,
 \qquad w_j\in\supp u\,,\quad\omega_j\in W\,.
\end{equation*}
Passing to a subsequence, we have~$w_j\to w\in\supp u$ by compactness. Also~$\omega_j\to\theta$, so~$\theta\in W$ by closedness. By~\eqref{eq:positive-root} with~$\alpha=\theta\cdot w_j$, we have~$|\theta\cdot w_j-t|\le16^2\delta_j/s$ and hence~$t=\theta\cdot w$. We have proved that
\begin{equation*}
 \limsup_{\delta\downarrow0}\ind_{\mathcal K_s(u_\delta,W)}((s+\delta t)\theta)
 \le\ind_W(\theta)\ind_{\{\theta\cdot w:w\in\supp u\}}(t)\,.
\end{equation*}
The integrand in the volume formula is bounded by a dimensional constant on the fixed set~$S^{d-1}\times[-16,16]$. We may therefore bound the upper limit of the integrals by the integral of the upper limit. Integration in~$t$ gives~$L_\theta(\supp u)$ on~$W$, proving~\eqref{eq:one-volume} and the uniform bound for the volume ratio.
\end{proof}

\subsection{Averages of independent translates}

We shall replace~$f$ by the average of~$M$ small densities centered at independent points with density~$f$. By Lemma~\ref{lem:local-limit}, $|\mathcal K_s(u_\delta,W)|\le C_ds^n\delta$ and~$E_s(u_\delta,W)\le C_d\|u\|_\infty^2/\delta$. Thus the sum of the~$M$ volumes is bounded by~$C_ds^n M\delta$. The diagonal terms in the square integral of the average carry a factor~$M^{-2}$, so their sum is bounded by a constant times~$(M\delta)^{-1}$ when the densities before dilation are uniformly bounded. We will keep~$M\delta$ fixed and let~$M$ tend to infinity.

\begin{proof}[Proof of Proposition~\ref{prop:replace}]
Fix~$\Gamma,\varepsilon>0$ and a finite set~$\Scal\subset[8,\infty)$. Let~$f$ be the given probability density and~$U,P_1,\ldots,P_J$ the given sets of directions. We shall use Lemma~\ref{lem:angular} to choose the law of the densities and to retain most of each set of directions. In the expansion of~$E_s$ the diagonal terms will account for the increase allowed in~\eqref{eq:replace-old} and~\eqref{eq:replace-energy}. We will show that the sum over distinct pairs converges in probability to the original square integral on the retained directions.

\emph{Step 1. Construction of the random density.}
In Lemma~\ref{lem:angular} take~$A=U$ and~$D=\bigcup_{b=1}^J P_b$, with~$D=\varnothing$ if~$J=0$. Choose~$0<\eta<1/4$ so small that
\begin{equation*}
 C_d\eta<\frac{\varepsilon}{2}\,,\qquad
 \frac{C_d\Gamma\eta}{b_d}<\frac{\varepsilon}{4}\,,
\end{equation*}
where~$C_d$ dominates the constants in~\eqref{eq:exceptional-directions} and~\eqref{eq:old-directions}. Let~$G_A,G_D$ and~$u$ be given by Lemma~\ref{lem:angular}, with~$u$ constructed by~\eqref{eq:tree-construction}. Write~$L_0$ for the number denoted by~$L$ in that lemma.

We can choose admissible subsets
\begin{equation*}
 V\subseteq U\cap G_A\,,\qquad P_b^-\subseteq P_b\cap G_D\quad(1\le b\le J)
\end{equation*}
such that
\begin{equation*}
 \sigma(U\setminus V)+\sum_{b=1}^J\sigma(P_b\setminus P_b^-)<\varepsilon\,.
\end{equation*}
Indeed, disjointness of the~$P_b$ and~\eqref{eq:exceptional-directions} bound the loss outside~$G_A$ and~$G_D$ by~$\varepsilon/2$. Removing the boundaries of~$\Theta,U,P_1,\ldots,P_J$ costs no measure. In the coordinates of~\eqref{eq:patch}, each remaining open set is a countable union of closed boxes contained in it. Taking finite unions of these boxes gives compact sets with null boundaries, and we may take the additional loss to be less than~$\varepsilon/2$ in total.

With the sets~$V$ and~$P_b^-$ fixed, we now choose the scale~$\delta$ of the~$M$ copies of~$u$. On~$V$, the expected projected length and square integral in~\eqref{eq:active-directions} are bounded by~$C_d/L_0$ and~$C_dL_0$, respectively. To obtain the dependence on~$\Gamma$ in~\eqref{eq:replace-volume} and~\eqref{eq:replace-energy}, we therefore choose~$M\delta$ so that
\begin{equation*}
 \frac{M\delta}{L_0}=\frac1\Gamma\,,\qquad
 \frac{L_0}{M\delta}=\Gamma\,.
\end{equation*}
For~$M\in\N$ take independent pairs~$(Y_j,u_j)$, $1\le j\le M$, of common law. In each pair~$Y_j$ has density~$f$, and~$u_j$ is a copy of~$u$ independent of~$Y_j$. We set
\begin{equation}\label{eq:empirical}
 \delta=\frac{L_0}{M\Gamma}\,,\qquad
 \gamma_j(z)=\delta^{-d}u_j\left(\frac{z-Y_j}{\delta}\right)\,,\qquad
 g_M=\frac1M\sum_{j=1}^M\gamma_j\,.
\end{equation}
From now on the law of~$(Y_j,u_j)$ is fixed as~$M\to\infty$. For all sufficiently large~$M$ we have~$\delta<1/100$ and~$\supp\gamma_j\subset B(Y_j,16\delta)\subset B$ almost surely, since~$F=\supp f$ is compactly contained in~$B$.

For~\eqref{eq:replace-support} it suffices to show that all these balls lie in~$F$ with probability tending to one. The set~$F$ may have an irregular boundary. We use the smallness of~$f$ near~$F^c$ instead of estimating the volume of a neighborhood of the boundary. If~$y\in F$ and~$\operatorname{dist}(y,F^c)\le16\delta$, choose~$z\in F^c$ with~$|y-z|\le17\delta$. Since~$f(z)=0$ and~$\nabla f(z)=0$, Taylor's formula yields
\begin{equation*}
 0\le f(y)\le\tfrac12(17\delta)^2\|\nabla^2 f\|_\infty\,.
\end{equation*}
Integrating over this part of~$F$ and summing over the~$M$ centers gives
\begin{equation}\label{eq:nesting}
 \begin{aligned}
 \Prob(\supp g_M\not\subseteq F)
 &\le M\Prob\big(\operatorname{dist}(Y_1,F^c)\le16\delta\big)\\
 &\le C_f M\delta^2=\frac{C_fL_0^2}{M\Gamma^2}\longrightarrow0\,.
 \end{aligned}
\end{equation}

\emph{Step 2. The volume of~$\mathcal K_s(g_M,V)$.}
Fix~$s\in\Scal$. Since~$\supp g_M=\bigcup_{j=1}^M\supp\gamma_j$, we have
\begin{equation}\label{eq:volume-average}
 |\mathcal K_s(g_M,V)|
 \le\sum_{j=1}^M|\mathcal K_s(\gamma_j,V)|
 =\frac{s^nL_0}{\Gamma}\,\frac1M\sum_{j=1}^M
 \frac{|\mathcal K_s(\gamma_j,V)|}{s^n\delta}\,.
\end{equation}
For each~$M$ the~$M$ ratios on the right are independent and identically distributed. Their measurability follows as in the proof of Lemma~\ref{lem:tree}. In fact, addition of the fixed compact set~$sV$ preserves continuous dependence of the supports on the translation parameters in the Hausdorff metric. If~$V=\varnothing$, all the volumes are zero.

The ratios in~\eqref{eq:volume-average} are bounded by~$C_d$ by Lemma~\ref{lem:local-limit}. Translation does not affect the volume, so in the expectation we may use one random density~$u$ for all~$M$, varying only~$\delta$. Applying Fatou's lemma to~$C_d-|\mathcal K_s(u_\delta,V)|/(s^n\delta)$ and using~\eqref{eq:one-volume} and~\eqref{eq:active-directions}, we obtain
\begin{align*}
 \limsup_{M\to\infty}\E\sum_{j=1}^M|\mathcal K_s(\gamma_j,V)|
 &\le\frac{s^nL_0}{\Gamma}\,
 \E\left[\limsup_{M\to\infty}
 \frac{|\mathcal K_s(u_\delta,V)|}{s^n\delta}\right]\\
 &\le\frac{b_ds^nL_0}{\Gamma}
 \int_V\E L_\theta(\supp u)\,d\sigma(\theta)
 \le C_d\,\frac{s^n}{\Gamma}\,.
\end{align*}
Moreover, independence and the uniform bound on the ratios give
\begin{equation*}
 \Var\left(\sum_{j=1}^M|\mathcal K_s(\gamma_j,V)|\right)
 \le\frac{C_ds^{2n}L_0^2}{M\Gamma^2}\longrightarrow0\,.
\end{equation*}
Consequently~\eqref{eq:volume-average} and Chebyshev's inequality give~\eqref{eq:replace-volume} with probability tending to one, provided~$C_1$ is at least the dimensional constant in the estimate for the expectation.

\emph{Step 3. The diagonal terms in the square integral.}
For~$s\in\Scal$ and~$W\in\{V,P_1^-,\ldots,P_J^-\}$, expand the square in~\eqref{eq:energy} as
\begin{equation}\label{eq:energy-split}
 E_s(g_M,W)
 =\frac1{M^2}\sum_{j=1}^M E_s(\gamma_j,W)
 +\frac1{M^2}\sum_{j\ne\ell}s^n\langle A_s^W\gamma_j,A_s^W\gamma_\ell\rangle\,,
\end{equation}
where the inner product is in~$L^2(\R^d)$ and the sum runs over ordered pairs of distinct indices in~$\{1,\ldots,M\}$. By the choice of~$\delta$ in~\eqref{eq:empirical},
\begin{equation}\label{eq:diagonal}
 \frac1{M^2}\sum_{j=1}^M E_s(\gamma_j,W)
 =\frac{\Gamma}{L_0}\,\frac1M\sum_{j=1}^M\delta E_s(\gamma_j,W)\,.
\end{equation}
The variables~$\delta E_s(\gamma_j,W)$ are independent and bounded uniformly in~$M$ by Lemma~\ref{lem:local-limit} and the deterministic bound for~$\|u\|_\infty$ in Lemma~\ref{lem:angular}. Thus the variance of their average is~$O(M^{-1})$. Since translating~$\gamma_j$ simply translates~$A_s^W\gamma_j$, we have~$\E E_s(\gamma_j,W)=\E E_s(u_\delta,W)$. By~\eqref{eq:one-energy} and dominated convergence, the expression in~\eqref{eq:diagonal} converges in probability to
\begin{equation}\label{eq:diag-limit}
 \frac{\Gamma}{b_dL_0}\int_W\E\|R_\theta u\|_2^2\,d\sigma(\theta)\,.
\end{equation}
For~$W=V$ this limit is at most~$C_d\Gamma$ by~\eqref{eq:active-directions}. For~$W=P_b^-$ it is at most~$C_d\Gamma\eta/b_d<\varepsilon/4$ by~\eqref{eq:old-directions} and our choice of~$\eta$.

\emph{Step 4. The off-diagonal terms.}
For the pairs~$j\ne\ell$ in~\eqref{eq:energy-split} we claim that
\begin{equation}\label{eq:cross-goal}
 \frac1{M^2}\sum_{j\ne\ell}s^n\langle A_s^W\gamma_j,A_s^W\gamma_\ell\rangle
 \longrightarrow E_s(f,W)\qquad\text{in probability}\,.
\end{equation}
It is important here to recover~$E_s(f,W)$ with coefficient one. We first compute the expectation and then show that the variance tends to zero.

The mean density~$\overline g_M=\E g_M=\E\gamma_j$ is a convolution, since~$Y_j$ has density~$f$ and is independent of~$u_j$. In particular,
\begin{equation}\label{eq:mean-copy}
 \overline g_M=f*(\E u)_\delta\longrightarrow f\qquad\text{in }L^2(\R^d)\,,
\end{equation}
where~$(\E u)_\delta$ denotes the dilation in~\eqref{eq:copy}. Indeed, $\E u$ has integral one and is supported in~$B(0,16)$, so
\begin{equation*}
 \|\overline g_M-f\|_2
 \le\int_{\R^d}\E u(z)\,\|f(\cdot-\delta z)-f\|_2\,dz
 \le\sup_{|h|\le16\delta}\|f(\cdot-h)-f\|_2\longrightarrow0\,.
\end{equation*}
For~$1\le j,\ell\le M$, $j\ne\ell$, put
\begin{equation*}
 Z_{j\ell}=s^n\langle A_s^W\gamma_j,A_s^W\gamma_\ell\rangle\,.
\end{equation*}
By independence and Fubini's theorem, $\E Z_{j\ell}=E_s(\overline g_M,W)$. Since~$\|A_s^W(\overline g_M-f)\|_2\le\|\overline g_M-f\|_2$, we obtain
\begin{equation*}
 \E\left[\frac1{M^2}\sum_{j\ne\ell}Z_{j\ell}\right]
 =\frac{M(M-1)}{M^2}\,E_s(\overline g_M,W)\longrightarrow E_s(f,W)\,.
\end{equation*}

For the variance we distinguish pairs of summands according to the indices they share. In this calculation~$C_*$ may depend on~$d,s,f,\Gamma,L_0$ and the bound for~$\|u\|_\infty$, but is independent of~$M$. By Lemma~\ref{lem:local-limit} and Cauchy--Schwarz,
\begin{equation*}
 0\le Z_{j\ell}\le E_s(\gamma_j,W)^{1/2}E_s(\gamma_\ell,W)^{1/2}
 \le C_*/\delta\le C_*' M\,.
\end{equation*}
Averaging over just one of the two indices gives a bound independent of~$M$. Indeed, $\|\overline g_M\|_\infty\le\|f\|_\infty$ by~\eqref{eq:mean-copy} and~$\int A_s^W\gamma_j=\sigma(W)\le1$. It follows that
\begin{equation}\label{eq:conditional-cross}
 \E[Z_{j\ell}\mid Y_j,u_j]
 =s^n\langle A_s^W\gamma_j,A_s^W\overline g_M\rangle
 \le s^n\|f\|_\infty\,.
\end{equation}
Consequently~$\E Z_{j\ell}^2\le C_*' M\,\E Z_{j\ell}\le C_* M$, after enlarging~$C_*$. If~$j,\ell,k$ are distinct, then~$Z_{j\ell}$ and~$Z_{jk}$ are independent conditional on~$(Y_j,u_j)$. By~\eqref{eq:conditional-cross},
\begin{equation*}
 \E[Z_{j\ell}Z_{jk}]
 =\E\big[\E[Z_{j\ell}\mid Y_j,u_j]\,\E[Z_{jk}\mid Y_j,u_j]\big]\le C_*\,.
\end{equation*}
Since~$Z_{j\ell}=Z_{\ell j}$, this estimate covers every pair with exactly one common index.

Pairs with disjoint index sets have zero covariance. For each ordered pair~$(j,\ell)$ there are two ordered pairs with both indices in common and at most~$4(M-2)$ with exactly one in common. Each covariance is bounded above by the expectation of the product, by nonnegativity. Thus
\begin{equation}\label{eq:cross-variance}
 \Var\left(\frac1{M^2}\sum_{j\ne\ell} Z_{j\ell}\right)
 \le \frac{C_*}{M^4}\big(2M^2\cdot M+4M^3\big)
 \longrightarrow0\,.
\end{equation}
Chebyshev's inequality,~\eqref{eq:cross-variance} and the limit of the expectation prove~\eqref{eq:cross-goal}.

Returning to~\eqref{eq:energy-split}, we combine the diagonal limit~\eqref{eq:diag-limit} with~\eqref{eq:cross-goal} to obtain, in probability,
\begin{equation*}
 E_s(g_M,W)\longrightarrow E_s(f,W)
 +\frac{\Gamma}{b_dL_0}\int_W\E\|R_\theta u\|_2^2\,d\sigma(\theta)\,.
\end{equation*}
For~$W=V$ the limit is at most~$E_s(f,U)+C_d\Gamma$, and for~$W=P_b^-$ it is at most~$E_s(f,P_b)+\varepsilon/4$. Here we used positivity, $V\subseteq U$, $P_b^-\subseteq P_b$ and the estimates following~\eqref{eq:diag-limit}.

We choose~$C_1\ge1$ to dominate the dimensional constants in the volume and diagonal estimates. For each~$s\in\Scal$, the bounds on the limits for~$W=V$ and~$W=P_b^-$, $1\le b\le J$, give~\eqref{eq:replace-energy} and~\eqref{eq:replace-old} with probability tending to one. We have already proved the same for the volume bound~\eqref{eq:replace-volume} and, by~\eqref{eq:nesting}, for~$\supp g_M\subseteq\supp f$. Since~$\Scal$ and the family of direction sets are finite, the sum of the failure probabilities tends to zero. For sufficiently large~$M$ we can therefore take~$g=g_M$ in a single realization satisfying all the requirements.
\end{proof}
\section{Proof of Theorem~\ref*{thm:general}}\label{sec:iteration}

We now combine Proposition~\ref{prop:replace} and Lemma~\ref{lem:select} to prove Theorem~\ref{thm:general}. Fix a nonempty finite set~$\Scal\subset[8,\infty)$ and~$L\in\N$. Our aim is to find one probability density~$f$ in~$B$ such that at every~$s\in\Scal$ we can apply Lemma~\ref{lem:criterion} on a set of directions of measure at least a dimensional constant times
\begin{equation}\label{eq:beta}
 \beta=\frac1{\max\{K_L(\Scal),2^{nL}\}}\,.
\end{equation}
We use the same directions for all~$s\in\Scal\cap[2^{jL},2^{(j+1)L})$. We treat the occupied intervals in increasing order, so that the contributions to the square integral from preceding intervals are bounded by a geometric sum.

\subsection{Choice of parameters}

Let~$K=K_L(\Scal)$, and let~$j_1<\cdots<j_K$ be the integers counted in~\eqref{eq:interval-count}. For~$1\le b\le K$ write
\begin{equation}\label{eq:block-radii}
 R_b=2^{j_bL}\,,\qquad
 \mathcal B_b=\Scal\cap[R_b,2^LR_b)\,,\qquad
 \Gamma_b=\frac{R_b^n}{\beta}\,.
\end{equation}
The left endpoint~$R_b$ in~\eqref{eq:block-radii} need not belong to~$\Scal$. Since~$\min\Scal\ge8$, we have~$R_1\ge1$, and~$R_{b+1}\ge 2^LR_b$ for~$b<K$. Recall that~$a=\sigma(\Theta)>0$, and put
\begin{equation}\label{eq:parameters}
 \tau=\beta^{1/n}\,,\qquad \varepsilon=\frac{a\beta}{1000K}\,.
\end{equation}
We need~$K\beta\le1$ in order to choose disjoint sets of directions of measure comparable to~$\beta$. We also need~$\tau\le2^{-L}$ so that~$\mathcal B_b\subseteq[R_b,R_b/\tau]$, as required by Lemma~\ref{lem:select}. These are the two restrictions in~\eqref{eq:beta}.

For~$s\in\mathcal B_b$ set~$\rho=R_b/s$. The choice of~$\Gamma_b$ is dictated by the identities
\begin{equation}\label{eq:balance}
 \rho^n\frac{s^n}{\Gamma_b}=\beta\,,\qquad
 \rho^{-n}\beta^2\Gamma_b=\beta s^n\,.
\end{equation}
Indeed, the volume bound~$C_1s^n/\Gamma_b$ in~\eqref{eq:replace-volume} is multiplied by~$4^n\rho^n$ in~\eqref{eq:select-volume}. The increase~$C_1\Gamma_b$ in~\eqref{eq:replace-energy} is multiplied by~$4^n\rho^{-n}\beta^2$ in~\eqref{eq:select-energy}. In addition to the errors of size~$\varepsilon$, we must estimate the part of the square integral already present before step~$b$.

\subsection{Inductive choice of the density and the directions}

Choose a probability density~$f_0$ in~$B$, fixed once for each~$d$, and set~$U_0=\Theta$. At the end of step~$b$ we shall have a probability density~$f_b$ and pairwise disjoint admissible sets
\begin{equation*}
 U_b\,,\quad P_1^{(b)},\ldots,P_b^{(b)}\,.
\end{equation*}
Here~$U_b$ consists of the directions still available. For~$1\le c\le b$, the superscript in~$P_c^{(b)}$ indicates the part of the set chosen for~$\mathcal B_c$ that remains after step~$b$.

Suppose~$1\le b\le K$ and~$\sigma(U_{b-1})\ge a/2$. Apply Proposition~\ref{prop:replace} to~$f_{b-1}$, the set~$U_{b-1}$ and the earlier sets~$P_c^{(b-1)}$, $1\le c<b$. We use the entire set~$\Scal$ of radii, with~$\Gamma=\Gamma_b$ and~$\varepsilon$ as in~\eqref{eq:parameters}. Denote the resulting density by~$g_b$ and the retained sets by~$V_b\subseteq U_{b-1}$ and~$P_c^{(b)}\subseteq P_c^{(b-1)}$. In particular,
\begin{equation*}
 \sigma(U_{b-1}\setminus V_b)
 +\sum_{c=1}^{b-1}\sigma\big(P_c^{(b-1)}\setminus P_c^{(b)}\big)<\varepsilon\,.
\end{equation*}

We next apply Lemma~\ref{lem:select} to~$g_b,V_b$, with~$R=R_b$, $\mathcal B=\mathcal B_b$ and~$\tau,\varepsilon$ as in~\eqref{eq:parameters}. For the estimates in~\eqref{eq:select-old} we take
\begin{equation*}
 \mathcal W=\{V_b\}\cup\{P_c^{(b)}:1\le c<b\}\,.
\end{equation*}
Including~$V_b$ here will allow us to estimate~$E_s$ on the directions left for later intervals. Let~$f_b$ be the new density and~$P\subseteq V_b$ the selected set. By~\eqref{eq:select-mass},
\begin{equation*}
 \sigma(P)\ge\beta\sigma(V_b)-\varepsilon
 \ge\beta(a/2-\varepsilon)-\varepsilon\ge a\beta/4\,.
\end{equation*}
We choose~$P_b^{(b)}\subseteq P$ of measure exactly~$a\beta/4$. Indeed, the function~$t\mapsto\sigma(P\cap\{\omega:\omega_1\le t\})$ is continuous on~$[-1,1]$ since~$\sigma(\{\omega:\omega_1=t\})=0$. Intersecting with a suitable closed half-space therefore gives an admissible set of the required measure. By inclusion and positivity, the upper bounds in~\eqref{eq:select-volume} and~\eqref{eq:select-energy} still hold on~$P_b^{(b)}$.

Finally, choose an admissible~$U_b\subseteq V_b\setminus P_b^{(b)}$ with
\begin{equation*}
 \sigma(U_b)\ge\sigma(V_b)-a\beta/4-\varepsilon
 \ge\sigma(U_{b-1})-a\beta/4-2\varepsilon\,.
\end{equation*}
As in the proof of Proposition~\ref{prop:replace}, we approximate the open set~$\intr V_b\setminus P_b^{(b)}$ from within by finite unions of closed boxes in the coordinates of~\eqref{eq:patch}, using~$\sigma(\partial V_b)=0$. The sets obtained are pairwise disjoint. Iteration gives
\begin{equation}\label{eq:remaining}
 \sigma(U_b)\ge a-b(a\beta/4+2\varepsilon)\ge a/2
 \qquad(0\le b\le K)\,,
\end{equation}
since~$K\beta\le1$ and~$2K\varepsilon=a\beta/500$. In particular,~\eqref{eq:remaining} justifies the assumption on~$\sigma(U_{b-1})$ at each step. We also have, by~\eqref{eq:replace-support} and~\eqref{eq:select-mass},
\begin{equation}\label{eq:all-supports}
 \supp f_b\subseteq\supp g_b\subseteq\supp f_{b-1}
 \qquad(1\le b\le K)\,.
\end{equation}

\subsection{Estimates at the time of selection}

Before using~\eqref{eq:balance} we show that~$E_s(g_b,V_b)\lesssim_d\Gamma_b$ for every~$s\in\Scal$. The initial bound~$E_s(f_0,\Theta)\le C_0$ is uniform in~$s$. In fact, for fixed~$x\in\R^d$, any two directions~$\omega,\theta$ with~$x-s\omega,x-s\theta\in B$ satisfy~$|\omega-\theta|\le2/s$. The set of such directions is contained, if nonempty, in a spherical cap of measure at most~$C_ds^{-n}$. Hence
\begin{equation*}
 E_s(f_0,\Theta)\le s^n\|A_sf_0\|_\infty\|A_sf_0\|_1
 \le C_d\|f_0\|_\infty=:C_0\,.
\end{equation*}

For~$1\le c\le b$ we have
\begin{align*}
 E_s(g_c,V_c)&\le E_s(f_{c-1},U_{c-1})+C_1\Gamma_c+\varepsilon\,,\\
 E_s(f_c,U_c)&\le E_s(f_c,V_c)\le E_s(g_c,V_c)+\varepsilon\,.
\end{align*}
Here we used~\eqref{eq:replace-energy} for~$g_c$, then inclusion~$U_c\subseteq V_c$ and~\eqref{eq:select-old} for~$W=V_c$. Iterating up to~$g_b$ gives
\begin{equation}\label{eq:initial-energy}
 E_s(g_b,V_b)\le C_0+C_1\sum_{c=1}^b\Gamma_c+2b\varepsilon
 \le C_3\Gamma_b\,,\qquad C_3=C_0+2C_1+1\,.
\end{equation}
Indeed, $\Gamma_{c+1}\ge2\Gamma_c$ implies~$\sum_{c=1}^b\Gamma_c\le2\Gamma_b$, while~$2K\varepsilon\le1\le\Gamma_b$. The absence of a multiplicative loss on~$E_s(f_{c-1},U_{c-1})$ is essential for this summation.

For~$s\in\mathcal B_b$ and~$\rho=R_b/s$, we now apply~\eqref{eq:select-volume} and~\eqref{eq:replace-volume}. By~\eqref{eq:balance} and~$\varepsilon\le\beta$,
\begin{align}
 |\mathcal K_s(f_b,P_b^{(b)})|
 &\le4^n\rho^n|\mathcal K_s(g_b,V_b)|+\varepsilon \notag\\
 &\le4^n\rho^n(C_1s^n/\Gamma_b+\varepsilon)+\varepsilon \notag\\
 &\le\big(4^n(C_1+1)+1\big)\beta\,.\label{eq:block-volume}
\end{align}
For the square integral we use~\eqref{eq:select-energy} together with~\eqref{eq:initial-energy} and~\eqref{eq:balance}, obtaining
\begin{equation}\label{eq:block-energy}
 \begin{aligned}
 E_s(f_b,P_b^{(b)})&\le4^n\rho^{-n}\beta^2 E_s(g_b,V_b)+\varepsilon\\
 &\le4^n\rho^{-n}\beta^2 C_3\Gamma_b+\varepsilon
 \le(4^n C_3+1)\beta s^n\,.
 \end{aligned}
\end{equation}

\begin{proof}[Conclusion of the proof of Theorem~\ref{thm:general}]
We take~$f=f_K$. Fix~$s\in\Scal$ and let~$b$ be the unique index for which~$s\in\mathcal B_b$. We verify~\eqref{eq:criterion} for~$f$ and~$P_b^{(K)}$. The loss in measure at each subsequent step is at most~$\varepsilon$, so
\begin{equation*}
 m_b:=\sigma(P_b^{(K)})\ge a\beta/4-(K-b)\varepsilon\ge a\beta/5\,.
\end{equation*}
Since~$P_b^{(K)}\subseteq P_b^{(b)}$, the support inclusions~\eqref{eq:all-supports} and the volume estimate~\eqref{eq:block-volume} give
\begin{equation*}
 |\mathcal K_s(f,P_b^{(K)})|\le|\mathcal K_s(f_b,P_b^{(b)})|
 \le\big(4^n(C_1+1)+1\big)\beta\,.
\end{equation*}

For each~$b<c\le K$, the density changes twice. Applying~\eqref{eq:select-old} and then~\eqref{eq:replace-old} gives
\begin{align*}
 E_s(f_c,P_b^{(c)})
 &\le E_s(g_c,P_b^{(c)})+\varepsilon\\
 &\le E_s(f_{c-1},P_b^{(c-1)})+2\varepsilon\,.
\end{align*}
Summing from~$c=b+1$ to~$K$ and using~\eqref{eq:block-energy}, we obtain
\begin{align*}
 E_s(f,P_b^{(K)})&\le E_s(f_b,P_b^{(b)})+2(K-b)\varepsilon\\
 &\le (4^n C_3+1)\beta s^n+2K\varepsilon
 \le (4^n C_3+2)\beta s^n\,.
\end{align*}
Since~$\beta\le5m_b/a$, we have proved~\eqref{eq:criterion} with
\begin{equation*}
 C=\frac5a\max\{4^n(C_1+1)+1,\,4^n C_3+2\}\,.
\end{equation*}
This constant depends only on~$d$. Lemma~\ref{lem:criterion} at the common height~$\lambda_d=1/(2C)$ now gives
\begin{equation*}
 \lambda_d|\{x:A_s f(x)>\lambda_d\}|\ge\frac{m_b}{8C^2}
 \ge\frac{a\beta}{40C^2}\qquad(s\in\Scal)\,.
\end{equation*}
In view of~\eqref{eq:beta}, this proves~\eqref{eq:general} with~$\kappa_d=a/(40C^2)$.
\end{proof}
\section{Characteristic functions and divergence}\label{sec:divergence}

We give two consequences of the estimates for finite sets of radii. First we show that the lower bound for the weak type constant persists when we restrict attention to characteristic functions. We then use a sequence of dilations and translations of the functions in Theorem~\ref{thm:main} to prove Theorem~\ref{thm:divergence}.

\subsection{Finite unions of cubes}

The supremum defining~$\mathfrak W(\Scal)$ in~\eqref{eq:weak-constant} is taken over smooth densities. To pass to characteristic functions we use the fact that a small cube captures only a small fraction of any sphere of fixed radius.

\begin{corollary}\label{cor:indicators}
Let~$d\ge2$ be an integer and~$\Scal\subset(0,\infty)$ be finite and nonempty. There exist a nonempty finite union~$E\subset\R^d$ of half-open dyadic cubes of the same side length and a number~$\alpha\in(0,1)$ such that
\begin{equation}\label{eq:indicators}
 \alpha\left|\left\{x:\max_{s\in\Scal} A_s\ind_E(x)>\alpha\right\}\right|
       \ge \tfrac1{16}\mathfrak W(\Scal)|E|\,.
\end{equation}
For~$M$ consecutive powers of two the left side can be at least~$c'_d|E|\log(2+M)$.
\end{corollary}

\begin{proof}
To prove~\eqref{eq:indicators} we approximate the spherical averages of a bounded function by those of a union of randomly chosen cubes. First observe that~$0<\mathfrak W(\Scal)\le\#\Scal$. The upper bound follows by summing the~$L^1$ estimates for~$A_s$, and positivity follows since each average of a probability density has integral one. We may therefore choose a probability density~$f$ in~$B$ and~$\lambda>0$ such that
\begin{equation*}
 G=\{x:\max_{s\in\Scal}A_s f(x)>\lambda\}\,,\qquad
 \lambda|G|\ge\mathfrak W(\Scal)/2\,.
\end{equation*}
Put~$B_f=\|f\|_\infty$, $u=f/B_f$ and~$\alpha=\lambda/(2B_f)$. We have~$0<\lambda<B_f$ since~$|G|>0$. On~$G$ the maximum of the averages of~$u$ exceeds~$2\alpha$. It suffices to find a finite union~$E$ of cubes as in the statement such that
\begin{equation*}
 |E|\le\frac{2}{B_f}\,,\qquad
 \left|\left\{x:\max_{s\in\Scal}|A_s(\ind_E-u)(x)|\ge\alpha\right\}\right|
 \le\frac{|G|}{2}\,.
\end{equation*}

For~$\ell\in\N$ partition~$\R^d$ into half-open dyadic cubes~$Q=2^{-\ell}(k+[0,1)^d)$, $k\in\Z^d$. Write
\begin{equation*}
 p_Q=\frac1{|Q|}\int_Q u\,,\qquad
 u_\ell=\sum_Q p_Q\ind_Q\,.
\end{equation*}
Let~$\xi_Q$ be independent random variables taking the values~$1$ and~$0$ with probabilities~$p_Q$ and~$1-p_Q$, respectively. Let~$E_\ell$ be the union of the cubes for which~$\xi_Q=1$. Only finitely many~$p_Q$ are nonzero, and
\begin{equation*}
 \E|E_\ell|=\sum_Q p_Q|Q|=\frac1{B_f}\,,\qquad
 \Var(|E_\ell|)=\sum_Q p_Q(1-p_Q)|Q|^2\le\frac{2^{-\ell d}}{B_f}\,.
\end{equation*}

Fix~$s\in\Scal$ and~$x\in\R^d$. In the expansion
\begin{equation*}
 A_s(\ind_{E_\ell}-u_\ell)(x)=\sum_Q(\xi_Q-p_Q)A_s\ind_Q(x)
\end{equation*}
the summands are independent and have mean zero. Thus
\begin{align*}
 \E|A_s(\ind_{E_\ell}-u_\ell)(x)|^2
 &=\sum_Q p_Q(1-p_Q)\big(A_s\ind_Q(x)\big)^2\\
 &\le\left(\sup_Q A_s\ind_Q(x)\right) A_su_\ell(x)\,.
\end{align*}
If~$x-s\omega$ and~$x-s\theta$ belong to the same cube~$Q$, then~$s|\omega-\theta|\le\sqrt d\,2^{-\ell}$. Consequently, for any fixed unit vector~$e\in S^{d-1}$, rotation invariance gives
\begin{equation*}
 \sup_{x,Q} A_s\ind_Q(x)
 \le\sigma\left(\left\{\omega:|\omega-e|\le\frac{\sqrt d\,2^{-\ell}}s\right\}\right)
 \longrightarrow0\,,
\end{equation*}
since~$\sigma(\{e\})=0$. Integrating the variance bound in~$x$ and using~$\int A_su_\ell=1/B_f$ gives~$\E\|A_s(\ind_{E_\ell}-u_\ell)\|_2^2\to0$.

The cube averages~$u_\ell$ converge to~$u$ in~$L^2$ by uniform continuity and compact support. Splitting~$\ind_{E_\ell}-u=(\ind_{E_\ell}-u_\ell)+(u_\ell-u)$ and using~$\|A_s(u_\ell-u)\|_2\le\|u_\ell-u\|_2$, we conclude that
\begin{equation*}
 \E\left\|\max_{s\in\Scal}|A_s(\ind_{E_\ell}-u)|\right\|_2^2
 \le 2\sum_{s\in\Scal}\left(\E\|A_s(\ind_{E_\ell}-u_\ell)\|_2^2
 +\|u_\ell-u\|_2^2\right)\longrightarrow0\,.
\end{equation*}
Here the finiteness of~$\Scal$ is used. With probability tending to one we have both~$|E_\ell|\le2/B_f$ and
\begin{equation*}
 \left\|\max_{s\in\Scal}|A_s(\ind_{E_\ell}-u)|\right\|_2^2\le\alpha^2|G|/2
\end{equation*}
by the variance estimate for~$|E_\ell|$ and Markov's inequality. Fix such a realization~$E=E_\ell$. Chebyshev's inequality shows that~$\max_{s\in\Scal}A_s\ind_E>\alpha$ on a subset of~$G$ of measure at least~$|G|/2$. In particular~$E$ is nonempty, and
\begin{equation*}
 \alpha|\{x:\max_{s\in\Scal}A_s\ind_E(x)>\alpha\}|
 \ge\frac{\lambda|G|}{4B_f}\ge\frac{\mathfrak W(\Scal)}{8B_f}
 \ge\frac{\mathfrak W(\Scal)}{16}|E|\,.
\end{equation*}
For~$M$ consecutive powers of two, $H=M$ in Corollary~\ref{cor:interval}. Substitution of~\eqref{eq:norm-growth} into~\eqref{eq:indicators} proves the last assertion.
\end{proof}

\subsection{Divergence at small radii and level sets at large radii}

The height~$\lambda_d$ in Theorem~\ref{thm:main} is independent of the number and location of the radii. We use the freedom to move the entire family of radii to obtain both assertions of Theorem~\ref{thm:divergence} for one function.

\begin{proof}[Proof of Theorem~\ref{thm:divergence}]
We will construct nonnegative functions~$u_j,v_j$ supported in a common compact set such that
\begin{equation*}
 g=\sum_{j=1}^\infty(u_j+v_j)\,,\qquad
 \sum_{j=1}^\infty\big(\|u_j\|_1+\|v_j\|_1\big)<\infty\,.
\end{equation*}
For~$u_j$ we want the averages at radii larger than~$2^j$ to exceed~$j$ on a set of measure tending to infinity. For~$v_j$ we want the same inequality at radii smaller than~$2^{-j}$ on all but a set of summably small measure in~$[0,1]^d$.

For each~$j\in\N$ choose~$M_j\in\N$ so large that
\begin{equation*}
 c_d\log(2+M_j)\ge\lambda_d\,2^{(d+1)j}\,.
\end{equation*}
Apply Theorem~\ref{thm:main} with~$M=M_j$ and starting index~$h=2j+3$. Denote the resulting probability density by~$f_j$ and let
\begin{equation}\label{eq:huge-set}
 \begin{aligned}
 \Scal_j&=\{2^k:k\in\Z,\ 2j+3\le k<2j+3+M_j\}\,,\\
 E_j&=\{x:\max_{s\in\Scal_j}A_s f_j(x)>\lambda_d\}\,.
 \end{aligned}
\end{equation}
By~\eqref{eq:main} and the support of~$f_j$,
\begin{equation*}
 |E_j|\ge2^{(d+1)j}\,,\qquad E_j\subset B(0,1+\max\Scal_j)\,.
\end{equation*}

\emph{Large radii.}
We take~$u_j(x)=(j/\lambda_d)f_j(2^j x)$ for~$x\in\R^d$. Then
\begin{equation*}
 \supp u_j\subset B(0,2^{-j})\,,\qquad
 \|u_j\|_1=\frac{j2^{-dj}}{\lambda_d}\,,\qquad
 A_{2^{-j}s}u_j(x)=\frac{j}{\lambda_d} A_s f_j(2^j x)\,.
\end{equation*}
For every~$x\in2^{-j}E_j$ at least one of these averages exceeds~$j$. Our choice of starting index ensures that~$2^{-j}s\ge2^{j+3}$ for every~$s\in\Scal_j$. Hence
\begin{equation}\label{eq:large-tail}
 |\{x:\sup_{k\ge j+3}A_{2^k}u_j(x)>j\}|
 \ge 2^{-dj}|E_j|\ge2^j\,.
\end{equation}

\emph{Small radii.}
Choose~$t_j\in2^\Z$ so small that~$t_j(1+\max\Scal_j)<2^{-j}$. Then~$t_jE_j\subset B(0,2^{-j})$. We shall cover most of~$[0,1]^d$ by translates of~$t_jE_j$. For~$Q=[-1,2]^d$ and any~$x\in[0,1]^d$ we have~$x-t_jE_j\subset Q$. A point~$y$ chosen uniformly in~$Q$ therefore satisfies
\begin{equation*}
 \Prob(x\in y+t_jE_j)=\frac{|x-t_jE_j|}{|Q|}=\frac{t_j^d|E_j|}{|Q|}\,.
\end{equation*}
Choose independently and uniformly in~$Q$ the points~$y_{j,1},\ldots,y_{j,L_j}$, where
\begin{equation*}
 L_j=\left\lceil\frac{2j|Q|}{t_j^d|E_j|}\right\rceil\,.
\end{equation*}
For each~$x\in[0,1]^d$ the probability that all the translates miss~$x$ is
\begin{equation*}
 \left(1-\frac{t_j^d|E_j|}{|Q|}\right)^{L_j}
 \le \exp\left(-L_j\frac{t_j^d|E_j|}{|Q|}\right)\le e^{-2j}\,.
\end{equation*}
Integrating in~$x$, we can fix the points so that
\begin{equation*}
 \left|[0,1]^d\setminus\bigcup_{\ell=1}^{L_j}(y_{j,\ell}+t_j E_j)\right|
 \le 2e^{-2j}\,.
\end{equation*}
With this choice, let
\begin{equation*}
 v_j(x)=\frac{j}{\lambda_d}\sum_{\ell=1}^{L_j}
 f_j\left(\frac{x-y_{j,\ell}}{t_j}\right)\qquad(x\in\R^d)\,.
\end{equation*}
We have~$\supp v_j\subset[-2,3]^d$. Since~$t_j^d|E_j|\le|Q|$, the definition of~$L_j$ gives
\begin{equation*}
 \|v_j\|_1=\frac{jL_j t_j^d}{\lambda_d}
 \le\frac j{\lambda_d}\left(\frac{2j|Q|}{|E_j|}+t_j^d\right)
 \le\frac{j(2j+1)|Q|}{\lambda_d|E_j|}
 \lesssim_d j^2 2^{-(d+1)j}\,.
\end{equation*}
If~$x\in y_{j,\ell}+t_jE_j$, then~$(x-y_{j,\ell})/t_j\in E_j$. By~\eqref{eq:huge-set} we can choose~$s\in\Scal_j$ such that
\begin{equation}\label{eq:small-tail}
 A_{t_js}v_j(x)\ge\frac{j}{\lambda_d}
 A_s f_j\left(\frac{x-y_{j,\ell}}{t_j}\right)>j\,,
 \qquad t_js\in2^\Z\,,\quad t_js<2^{-j}\,.
\end{equation}

We now set
\begin{equation*}
 g=\sum_{j=1}^\infty(u_j+v_j)\,.
\end{equation*}
By the estimates for~$\|u_j\|_1$ and~$\|v_j\|_1$,
\begin{equation*}
 \sum_{j=1}^\infty\big(\|u_j\|_1+\|v_j\|_1\big)
 \lesssim_d \sum_{j=1}^\infty\big(j2^{-dj}+j^2 2^{-(d+1)j}\big)<\infty\,.
\end{equation*}
Thus the nonnegative partial sums converge in~$L^1$ and almost everywhere to~$g$, which is supported in~$[-2,3]^d$. By positivity and Fubini's theorem, on a common set of full measure we have
\begin{equation*}
 A_{2^k}g\ge\max\{A_{2^k}u_j,A_{2^k}v_j\}
 \qquad(j\in\N,\ k\in\Z)\,,
\end{equation*}
since there are only countably many pairs~$(j,k)$.

The sum of the uncovered volumes is at most~$\sum_{j\ge1}2e^{-2j}<\infty$. By the Borel--Cantelli lemma almost every~$x\in[0,1]^d$ is covered for all sufficiently large~$j$. For these~$x$ and~$j$,~\eqref{eq:small-tail} gives an integer~$k<-j$ with~$A_{2^k}g(x)>j$. This proves~\eqref{eq:divergence}. Finally, for any~$\lambda>0$ and~$h\in\Z$,~\eqref{eq:large-tail} gives
\begin{equation*}
 |\{x:\sup_{k\ge h} A_{2^k}g(x)>\lambda\}|\ge 2^j
 \qquad(j>\lambda,\ j+3\ge h)\,.
\end{equation*}
Letting~$j\to\infty$ proves~\eqref{eq:far-tail}.
\end{proof}
\clearpage
\bibliographystyle{amsplain}
\bibliography{reference}
\end{document}